\documentclass[11pt]{article}
\usepackage[T1]{fontenc}
\usepackage{lmodern}
\usepackage[letterpaper,margin=1in]{geometry}
\usepackage{amsmath,amssymb,amsthm,graphicx,booktabs,array,cite,algorithm,algpseudocode,microtype}
\usepackage[hidelinks]{hyperref}
\usepackage{thm-restate}

\newtheorem{lemma}{Lemma}
\newtheorem{proposition}{Proposition}
\newtheorem{corollary}{Corollary}
\newtheorem{fact}{Fact}
\theoremstyle{definition}
\newtheorem{assumption}{Assumption}
\newtheorem{definition}{Definition}
\theoremstyle{remark}
\newtheorem{remark}{Remark}
\newcommand{\tr}{\operatorname{tr}}
\newcommand{\R}{\mathbb{R}}
\newcommand{\Sn}{\mathbb{S}^n}
\newcommand{\cD}{\mathcal{D}}
\newcommand{\T}{\mathcal{T}}
\newcommand{\Ps}{P^\star}
\newcommand{\As}{A_{P^\star}}
\newcommand{\Bb}{\bar B}
\newcommand{\Rb}{\bar R}
\newcommand{\norm}[1]{\left\|#1\right\|_2}
\newcommand{\diag}{\operatorname{diag}}
\begin{document}
\title{Convergence and Divergence of a Single-Loop Policy Gradient Method for Discrete-Time $H_\infty$ State-Feedback Control}
\author{Donghwan Lee\\[4pt]
\normalsize School of Electrical Engineering\\
\normalsize Korea Advanced Institute of Science and Technology (KAIST)\\
\normalsize Daejeon, South Korea\\
\normalsize \texttt{donghwan@kaist.ac.kr}}
\date{}
\maketitle

\begin{abstract}
The discrete-time $H_\infty$ state-feedback problem can be viewed as a zero-sum game between a controller and a disturbance. We study a simple single-loop algorithm for this game. In each iteration, a value matrix is updated by one damped Bellman update at the current gains with step size $\alpha$, and the gains of the two players are then updated by one gradient step with base step size $\eta$. We ask for which step sizes this algorithm converges, and we show how the ratio $\alpha/\eta$ affects convergence for small $\eta$. First, near a solution of the game Riccati equation with a stable closed-loop matrix, no condition on the ratio is needed: the algorithm converges linearly for every $\alpha\in(0,1]$ and every sufficiently small $\eta$. Second, suppose that $Q\succ0$, $R\succ0$, and that the least positive semidefinite solution in the admissible domain exists and is stabilizing. If $\alpha/\eta$ and $\eta$ are small enough, the algorithm converges linearly from the zero value matrix and from any initial gains in a prescribed bounded set. These gains need not be stabilizing. Third, the ratio condition cannot be dropped in general: for a class of unstable scalar systems with a positive state penalty, the iterates started from zero diverge if $\eta$ and $\eta/\alpha$ are small, even if the Riccati equation has such a solution. Thus the same game and zero initialization can give linear convergence or divergence depending on the relative step sizes. Divergence is also possible from a stabilizing gain pair. A numerical example, an inverted pendulum with a disturbance force, agrees with the theory.
\end{abstract}

\noindent\textbf{Keywords:} $H_\infty$ control, zero-sum games, policy gradient, value iteration, game algebraic Riccati equation, actor--critic methods.

\section{Introduction}
\emph{Problem.} The goal of $H_\infty$ state-feedback control is to limit the effect of the worst possible disturbance on the system. This problem can be written as a zero-sum linear-quadratic (LQ) game \cite{BasarBernhard}: the controller minimizes a quadratic cost, and the disturbance maximizes it. The solution of the game is given by a game algebraic Riccati equation (GARE). The classical way to solve this equation is value iteration started from zero \cite{BasarBernhard,Stoorvogel,AlTamimi}.

\emph{Motivation.} Each step of value iteration computes the exact saddle point of a quadratic function. Some learning methods replace this computation with gradient steps on the policies. For the linear quadratic regulator (LQR), which has only one player, such policy gradient methods converge globally from a stabilizing gain \cite{Fazel}. For zero-sum LQ games, most guarantees concern \emph{nested} methods: one player first computes an (approximate) best response, and only then does the other player take one step \cite{ZhangGames,Bu,Wu}. Dual-loop policy iteration \cite{CuiJiang} has the same structure. Related work treats mixed $H_2/H_\infty$ design \cite{ZhangMixed} and direct nonsmooth $H_\infty$ synthesis \cite{GuoHu}.

\emph{Algorithm.} In this paper there is no inner loop. We keep a symmetric matrix $P_k$ that represents the estimated continuation cost. Each iteration consists of two steps:
\begin{enumerate}
\item the \emph{value step} takes one damped Bellman step at the current gains with step size $\alpha$;
\item the \emph{policy step} moves both gains by one gradient step with base step size $\eta$, using the new estimate.
\end{enumerate}
This is the model-based core of an actor--critic method with two opposing actors, in which $P_k$ is the critic. For LQR, actor--critic methods with one or two time scales have been analyzed in \cite{YangAC,ZhouLu,ChenAC,Zeng}. A common design uses a fast critic and a slow actor. The reverse ordering also has precedents in reinforcement learning and games, as discussed below.

\emph{Question.} The two steps depend on each other. The value step uses the current policies, and the policy step uses an approximate continuation cost. Whether the errors die out or amplify each other depends on the step sizes. We therefore ask: \emph{for which $\alpha$ and $\eta$ does the algorithm converge, and which of the two steps should be faster?}

\emph{Contributions.} We give four answers.
\begin{enumerate}
\item \textbf{Near the solution, the ratio does not matter} (Theorem~\ref{thm:local}). We compute all eigenvalues of the linearized algorithm at a GARE solution. If the closed-loop matrix of this solution is stable, the algorithm is locally exponentially stable for every $\alpha\in(0,1]$ if and only if $\eta$ is below an explicit bound.
\item \textbf{Far from the solution, fast policies are sufficient} (Theorem~\ref{thm:global}). Under Assumption~\ref{as}, if $\eta$ is small and $\alpha\le\kappa\eta$ for a suitable $\kappa>0$, the algorithm converges linearly from $P_0=0$ and from all gains in a prescribed bounded set. The initial gains need not be stabilizing.
\item \textbf{A fast value step can cause divergence} (Theorem~\ref{thm:div}). Let $\sigma$ be the ratio of the disturbance and controller step sizes. For scalar games with $q>0$, $|a|>1$, $b,d\ne0$ and $\sigma d^2>b^2$, the algorithm started from zero diverges if $\eta$ and $\eta/\alpha$ are below explicit bounds. Proposition~\ref{prop:stable-start} shows that even a stabilizing initial pair can lead to divergence, by a different mechanism.
\item \textbf{Not every initial value matrix is allowed} (Proposition~\ref{prop:second}). Given a stabilizing GARE solution, every other solution in the admissible domain gives an unstable fixed point for all step sizes. An iteration initialized exactly there stays there.
\end{enumerate}

\emph{Proof idea.} The main difficulty is the second result. The Riccati operator $\T$ of the game is monotone but in general neither concave nor convex, so the concavity arguments known from LQR do not apply directly. We rely on monotonicity instead. If the policy step is fast enough, the policy error soon becomes small, and the value step is then a slightly perturbed step of damped value iteration. We compare the value iterates with two monotone sequences, one from below and one from above. A monotone sequence in a bounded interval can move only a bounded total distance, and this forces the iterates into a neighborhood of the GARE solution. There a weighted sum of the value error and the policy error decreases in every iteration. Matrix inequalities based on monotonicity were also used to analyze dynamic programming for LQR in \cite{LeeDP}.

\emph{Organization.} Section~\ref{sec:problem} defines the game and the algorithm. Section~\ref{sec:local} contains the local result and Section~\ref{sec:fast} the convergence result for fast policies. Section~\ref{sec:necessary} shows what can go wrong if the conditions of Section~\ref{sec:fast} are violated. Section~\ref{sec:num} presents a numerical example, and Section~\ref{sec:concl} concludes the paper. The appendices contain the intermediate results, all proofs, and additional observations. Each result of the main text is restated there, with its original number, before its proof. Appendix~\ref{sec:steps} collects the properties of the value step and of the policy step that all later proofs use.

\subsection*{Related Work and Differences}
Table~\ref{tab:rel} compares selected methods. Two distinctions matter for our analysis. The gains can be updated simultaneously even when their current cost is computed exactly. Conversely, a single Bellman update can be followed by an exact saddle-point calculation. Algorithm~\ref{alg} approximates both operations.

\emph{Policy gradients for LQ games.} Zhang \emph{et al.} \cite{ZhangGames} prove convergence for nested methods that approximate a best response before a projected outer update. They also test simultaneous gradient descent--ascent, including a natural policy gradient variant, from a stabilizing pair. That variant is the closest comparison for our policy step. Appendix~\ref{sec:gradJ} derives the difference between the two updates. Wu \emph{et al.} \cite{Wu} give last-iterate guarantees for nested methods in finite-horizon games, including a model-free method. We study the infinite-horizon recursion in which both players use the same newly updated value matrix.

\emph{Value iteration and data-based Riccati solvers.} The value-iteration scheme of Al-Tamimi \emph{et al.} \cite{AlTamimi} also allows zero initialization. It computes the saddle-point policies algebraically from the updated quadratic action value. Kiumarsi \emph{et al.} \cite{Kiumarsi} use off-policy trajectory data to solve the discrete-time $H_\infty$ game. Luo \emph{et al.} \cite{LuoPI} relate policy-iteration Q-learning for this game to Newton iteration. Here the model is known. Each gain takes just one gradient step, leaving an error that enters the next value update quadratically, as shown in \eqref{eq:pert} in Appendix~\ref{app:ineq}.

\emph{Learning both policies with a critic.} Morimoto and Doya \cite{Morimoto} used an actor, a disturbance policy and a critic for robust control, including an inverted pendulum. For nonlinear discrete-time systems, H.~Zhang \emph{et al.} \cite{OnlineHinf} update all three networks from trajectory data, Y.~Zhang \emph{et al.} \cite{Triggered} use event-triggered control updates, and Lin \emph{et al.} \cite{LinPG} train both policies by gradients of a learned action value. Lee and Lee \cite{RDDPG} use twin critics, replay and target networks for disturbance attenuation. Our analysis concerns the deterministic recursion for a quadratic state value and two linear gains. Its step-size bounds do not cover sampling or network approximation errors.

\emph{Relative update speeds.} Bhatnagar \emph{et al.} \cite{CriticActor} explain how a fast actor and a slow critic emulate value iteration in tabular decision processes. For zero-sum stochastic games, Guo \emph{et al.} \cite{GuoSingle} pair one Bellman update with a policy step inside a method that calls a best-response routine. Wei \emph{et al.} \cite{WeiSlow} combine a slow critic with optimistic gradient descent--ascent in discounted Markov games. Cen \emph{et al.} \cite{CenSlow} prove linear convergence to a regularized equilibrium using optimistic multiplicative weights and a value step proportional to the policy step times the entropy coefficient. Here the game is undiscounted and the gain updates use no regularization or optimism. We ask when fixed step sizes suffice from possibly destabilizing gains and when the same recursion diverges.

\emph{Policy iteration for continuous-time games.} Zhao \emph{et al.} \cite{ZhaoSingle} propose a single-loop policy iteration for \emph{continuous-time} linear games, in a model-based and a data-driven version. Each iteration solves a Lyapunov equation and then computes both gains from its solution in closed form. In this equation the disturbance term $\gamma^2L^\top L$ enters with a positive sign, and only the controller appears in the closed-loop matrix. The solution is therefore not the value of the current pair of policies, but the iteration converges to the GARE solution. The initial controller must stabilize the plant when no disturbance acts. Our method treats the discrete-time game, solves no Lyapunov equation, uses the current pair in a single Bellman step, and needs no stabilizing initial controller.

Li \emph{et al.} \cite{LiRelaxed} consider \emph{continuous-time} nonlinear affine games. They stop the policy evaluation early according to a relaxation factor in $(0,1]$ and then update both policies in closed form, starting from an admissible policy. Our $\alpha$ also damps the evaluation, but it multiplies a single fixed-policy Bellman residual, and its admissible size depends on $\eta$.

\emph{Policy iteration for discrete-time games.} Zong \emph{et al.} \cite{Zong} consider the same linear discrete-time game. They use a linear matrix inequality (LMI) to obtain an admissible initial gain pair for generalized policy iteration. Theorem~\ref{thm:global} allows all gain pairs in a prescribed bounded set, including pairs that destabilize the system, provided the initial value matrix and step sizes satisfy its hypotheses.

\emph{Scope of the contribution.} The question specific to \eqref{eq:Pup}--\eqref{eq:Gup} is how the two approximation errors interact. Theorem~\ref{thm:local} gives an exact local threshold independent of $\alpha$. Theorems~\ref{thm:global} and~\ref{thm:div} describe two sufficient regimes away from the solution. Corollary~\ref{cor} places both regimes in the same game with the same initialization. These results do not assert a sharp global boundary in $\alpha/\eta$.

\begin{table}[tb]
\centering
\caption{Comparison with related methods for zero-sum games}\label{tab:rel}
\footnotesize
\setlength{\tabcolsep}{3pt}
\newcolumntype{L}[1]{>{\raggedright\arraybackslash}p{#1}}
\begin{tabular}{@{}L{.155\textwidth}L{.105\textwidth}L{.175\textwidth}L{.155\textwidth}L{.185\textwidth}L{.145\textwidth}@{}}
\toprule
Reference & Time & Method & Value update & Policy update & Initialization\\
\midrule
Zhang \emph{et al.} \cite{ZhangGames} & discrete & nested policy gradient & exact policy cost & gradient, inner/outer loop & stabilizing inner gain\\[3pt]
Zhang \emph{et al.} \cite{ZhangGames} & discrete & simultaneous natural gradient (experiments) & exact policy cost & one step per player & stabilizing pair\\[3pt]
Wu \emph{et al.} \cite{Wu} & discrete$^{\dagger}$ & nested policy gradient & exact or sampled cost & natural gradient, inner/outer loop & feasible outer gain\\[3pt]
Al-Tamimi \emph{et al.} \cite{AlTamimi} & discrete & value iteration (Q-learning) & one value-iteration step & exact saddle point & zero value\\[3pt]
Zhao \emph{et al.} \cite{ZhaoSingle} & continuous & single-loop policy iteration & modified Lyapunov equation & closed form & stabilizing controller gain\\[3pt]
Li \emph{et al.} \cite{LiRelaxed} & continuous$^{\ddagger}$ & relaxed policy iteration & truncated evaluation & closed form & admissible policy\\[3pt]
Zong \emph{et al.} \cite{Zong} & discrete & generalized policy iteration & policy evaluation & policy improvement & gain pair from an LMI\\[3pt]
This paper & discrete & single-loop policy gradient & one damped step ($\alpha$) & one gradient step per player ($\eta$) & $P_0=0$, gains in a fixed bounded set\\
\bottomrule
\multicolumn{6}{@{}l}{\footnotesize $^{\dagger}$Finite horizon. $^{\ddagger}$Nonlinear, input-affine systems. The other entries concern linear systems.}
\end{tabular}
\end{table}

\subsection*{Notation}
$\Sn$ is the space of symmetric $n\times n$ matrices. For $X,Y\in\Sn$, $X\succeq Y$ ($X\succ Y$) means that $X-Y$ is positive semidefinite (positive definite), and $X\preceq Y$ ($X\prec Y$) means $Y\succeq X$ ($Y\succ X$). The symbols $\le$ and $<$ are used only for real numbers. For $X\preceq Y$ we write $[X,Y]=\{Z\in\Sn:X\preceq Z\preceq Y\}$. $\|\cdot\|_2$ is the Euclidean norm of a vector and the spectral norm of a matrix, $|\cdot|$ is the absolute value of a number, and $\rho(\cdot)$ is the spectral radius. $\tr(\cdot)$ is the trace, $\operatorname{Re}[\cdot]$ is the real part, $\diag(\cdot)$ is a (block) diagonal matrix, and $I$ is the identity matrix. Table~\ref{tab:notation} lists the symbols that are used most often, with the place of their definition.

\begin{table}[htb]
\centering
\caption{Frequently used symbols}\label{tab:notation}
\footnotesize
\begin{tabular}{@{}p{.25\textwidth}p{.52\textwidth}p{.15\textwidth}@{}}
\toprule
Symbol & Meaning & Definition\\
\midrule
$A,\ B,\ D$ & system matrices: $x_{t+1}=Ax_t+Bu_t+Dw_t$ & Section~\ref{sec:problem}\\
$Q,\ R,\ \gamma$ & state weight, input weight, desired gain bound & \eqref{eq:J}\\
$K,\ L$ & gains of the controller ($u=-Kx$) and the disturbance ($w=Lx$) & Section~\ref{sec:problem}\\
$G,\ \Bb,\ \Rb$ & stacked gain and stacked matrices; $A-\Bb G=A-BK+DL$ & \eqref{eq:stack}\\
\addlinespace
$F(P,G)$ & one-step cost matrix of the gain $G$ with continuation cost $P$ & \eqref{eq:F}\\
$H(P)$ & $\Rb+\Bb^\top P\Bb$, the quadratic part of $F(P,G)$ in $G$ & after \eqref{eq:F}\\
$\cD$ & admissible domain of $P$ & \eqref{eq:dom}\\
$\Gamma(P),\ A_P$ & saddle-point gain for $P$ and its closed-loop matrix & \eqref{eq:Gamma}\\
$\T(P)$ & Riccati operator; the GARE is $P=\T(P)$ & \eqref{eq:Gamma}\\
$\Ps,\ K^\star,\ L^\star,\ \As$ & GARE solution, its gains and its closed-loop matrix & after \eqref{eq:Gamma}\\
\addlinespace
$P_k,\ K_k,\ L_k,\ G_k$ & iterates of the algorithm & Algorithm~\ref{alg}\\
$\alpha,\ \eta$ & step sizes of the value step and of the policy step & Algorithm~\ref{alg}\\
$\sigma,\ \Lambda$ & ratio of the disturbance and controller step sizes, $\Lambda=\diag(I,-\sigma I)$ & \eqref{eq:Gup}\\
$P_G$ & cost matrix of a fixed stabilizing gain $G$ & \eqref{eq:PG}\\
$\bar P$ & ceiling, an upper bound for $P_0$ & Definition~\ref{def:ceil}\\
$E_k$ & policy error $G_k-\Gamma(P_k)$ & Section~\ref{sec:overview}\\
\bottomrule
\end{tabular}
\end{table}

\section{Problem and Algorithm}\label{sec:problem}
\subsection{The \texorpdfstring{$H_\infty$}{H-infinity} game}
Consider the linear system $x_{t+1}=Ax_t+Bu_t+Dw_t$ with state $x_t\in\R^n$, control input $u_t$ and disturbance $w_t$. The controller chooses $u$ to minimize, and the disturbance chooses $w$ to maximize, the cost
\begin{equation}\label{eq:J}
J(u,w)=\sum_{t=0}^{\infty}\bigl(x_t^\top Qx_t+u_t^\top Ru_t-\gamma^2w_t^\top w_t\bigr),
\end{equation}
where $Q\succeq0$, $R\succ0$ and $\gamma>0$. The last term penalizes large disturbances. The number $\gamma$ is the desired bound on the gain from $w$ to the weighted output $(Q^{1/2}x,R^{1/2}u)$.

Both players use linear policies, $u=-Kx$ and $w=Lx$. The closed-loop matrix is then $A-BK+DL$. To treat both players at once, we stack their gains and matrices as
\begin{equation}\label{eq:stack}
G=\begin{bmatrix}K\\-L\end{bmatrix},\quad \Bb=\begin{bmatrix}B&D\end{bmatrix},\quad \Rb=\begin{bmatrix}R&0\\0&-\gamma^2I\end{bmatrix},
\end{equation}
so that $A-BK+DL=A-\Bb G$ and $K^\top RK-\gamma^2L^\top L=G^\top\Rb G$.

For a fixed initial state, write $J(K,L)$ for \eqref{eq:J} under these policies. In the infinite-horizon saddle inequalities, a pair is admissible if $A-BK+DL$ is Schur stable. We compare only unilateral changes that yield an admissible pair. This restriction concerns the cost comparison and places no stability requirement on the initial gains of Algorithm~\ref{alg}.

\subsection{The game Riccati equation}
Suppose that both players use the gain $G$ for one step from state $x$. The next state is $(A-\Bb G)x$. If the continuation cost is the quadratic form of a matrix $P\in\Sn$ at the next state, the total cost is $x^\top F(P,G)x$ with
\begin{equation}\label{eq:F}
F(P,G)=Q+G^\top\Rb G+(A-\Bb G)^\top P(A-\Bb G).
\end{equation}
This function is quadratic in $G$. Its quadratic part is determined by the matrix $H(P)=\Rb+\Bb^\top P\Bb$. For each state, the one-step game has a unique saddle point in the actions if the cost is strictly convex in $u$ and strictly concave in $w$. This is the case for $P$ in the \emph{admissible domain}
\begin{equation}\label{eq:dom}
\cD=\{P\in\Sn: R+B^\top PB\succ0,\ \gamma^2I-D^\top PD\succ0\}.
\end{equation}
Indeed, the diagonal blocks of $H(P)$ are $H_{11}(P)=R+B^\top PB$ and $H_{22}(P)=D^\top PD-\gamma^2I$. For $P\in\cD$ the first is positive definite and the second is negative definite. Then $H(P)$ is invertible (Lemma~\ref{lem:inv} in Appendix~\ref{sec:steps}), and we define
\begin{equation}\label{eq:Gamma}
\begin{split}
\Gamma(P)&=H(P)^{-1}\Bb^\top PA,\qquad A_P=A-\Bb\,\Gamma(P),\\
\T(P)&=Q+A^\top PA-A^\top P\Bb H(P)^{-1}\Bb^\top PA.
\end{split}
\end{equation}
Here $\Gamma(P)$ is the saddle-point gain for $P$, $A_P$ is the resulting closed-loop matrix, and $\T(P)$ is the resulting cost. Lemma~\ref{lem:basic} in Appendix~\ref{sec:steps} makes this precise.

The GARE is the fixed-point equation $P=\T(P)$. Let $\Ps\succeq0$ be a solution in $\cD$, and let $K^\star$ and $-L^\star$ be the two blocks of $\Gamma(\Ps)$. Then the controller $u=-K^\star x$ guarantees an $\ell_2$-gain of at most $\gamma$ from $w$ to $(Q^{1/2}x,R^{1/2}u)$ when $x_0=0$ (Proposition~\ref{prop:gare}(i) in Appendix~\ref{sec:conseq}). When both players use these gains, the closed-loop matrix is $\As$. If $\rho(\As)<1$, as assumed for convergence, the pair also satisfies the infinite-horizon saddle inequalities in Proposition~\ref{prop:gare}(iii).

\subsection{Algorithm}
Exact value iteration is $P_{k+1}=\T(P_k)$. It uses the saddle-point gain $\Gamma(P_k)$ in every step. Algorithm~\ref{alg} replaces this by two simpler steps.
\begin{algorithm}[tb]
\caption{Single-loop $H_\infty$ policy gradient}\label{alg}
\begin{algorithmic}[1]
\Require $\alpha\in(0,1]$, $\eta>0$, $\sigma>0$, $P_0\in\Sn$, $K_0,L_0$
\For{$k=0,1,2,\dots$}
\State $A_k\gets A-BK_k+DL_k$
\State $P_{k+1}\gets(1-\alpha)P_k+\alpha\bigl(Q+K_k^\top RK_k-\gamma^2L_k^\top L_k+A_k^\top P_kA_k\bigr)$
\State $K_{k+1}\gets K_k-2\eta\bigl(RK_k-B^\top P_{k+1}A_k\bigr)$
\State $L_{k+1}\gets L_k+2\eta\sigma\bigl(D^\top P_{k+1}A_k-\gamma^2L_k\bigr)$
\EndFor
\end{algorithmic}
\end{algorithm}

\emph{Value step (line 3).} The new estimate is a weighted average of the old estimate $P_k$ and the one-step cost $F(P_k,G_k)$ of the current gains:
\begin{equation}\label{eq:Pup}
P_{k+1}=(1-\alpha)P_k+\alpha F(P_k,G_k).
\end{equation}

\emph{Policy step (lines 4--5).} With $P_{k+1}$ held fixed, the gradients of $\tr(F(P_{k+1},G))$ with respect to $K$ and $L$ at the current gains are
\begin{equation*}
2\bigl(RK_k-B^\top P_{k+1}A_k\bigr)\quad\text{and}\quad2\bigl(D^\top P_{k+1}A_k-\gamma^2L_k\bigr).
\end{equation*}
The controller takes a descent step of size $\eta$, and the disturbance takes an ascent step of size $\sigma\eta$. The ratio $\sigma>0$ is fixed throughout. In stacked form, with $\Lambda=\diag(I,-\sigma I)$,
\begin{equation}\label{eq:Gup}
G_{k+1}=G_k-2\eta\Lambda\bigl(H(P_{k+1})G_k-\Bb^\top P_{k+1}A\bigr).
\end{equation}

\emph{Relation to the gradient of $J$.} For a fixed gain $G$ with $\rho(A-\Bb G)<1$, the cost is $J=x_0^\top P_Gx_0$, where $P_G$ is the unique solution of
\begin{equation}\label{eq:PG}
P_G=F(P_G,G).
\end{equation}
For a stabilizing pair, the policy step \eqref{eq:Gup} approximates a natural policy gradient step for the expected cost $\tr(P_G)$. It uses the current estimate $P_{k+1}$ in place of the exact cost matrix $P_{G_k}$, so \eqref{eq:PG} is never solved. Appendix~\ref{sec:gradJ} derives this relation and the exact difference between the two steps.

\section{Local Convergence}\label{sec:local}
We first study the algorithm near a fixed point. There the algorithm behaves like its linearization, and the eigenvalues of the linearization can be computed exactly.
\begin{restatable}{theorem}{restatelocal}\label{thm:local}\leavevmode
\begin{enumerate}
\item[(i)] For all step sizes, a point $(P,G)$ with $P\in\cD$ is a fixed point of Algorithm~\ref{alg} if and only if $P=\T(P)$ and $G=\Gamma(P)$.
\item[(ii)] At such a point, let $\lambda_1,\dots,\lambda_n$ be the eigenvalues of $A_P$. The eigenvalues of the Jacobian are
\begin{equation}\label{eq:spec}
1-\alpha+\alpha\lambda_i\lambda_j\quad(i\le j)\qquad\text{and}\qquad1-2\eta z ,
\end{equation}
where $z$ runs over the eigenvalues of $\Lambda H(P)$, each counted $n$ times. All these $z$ satisfy $\operatorname{Re}[z]>0$.
\item[(iii)] If $\Ps\in\cD$ solves the GARE and $\rho(\As)<1$, then $(\Ps,\Gamma(\Ps))$ is locally exponentially stable for every $\alpha\in(0,1]$ if and only if
\begin{equation}\label{eq:etamax}
\eta<\eta_{\max}:=\min_z\operatorname{Re}[z]/|z|^2 ,
\end{equation}
where the minimum is over the eigenvalues $z$ of $\Lambda H(\Ps)$.
\end{enumerate}
\end{restatable}
The proof is given in Appendix~\ref{app:local}.

Theorem~\ref{thm:local} needs no relation between $\alpha$ and $\eta$. The reason is the linearized value step \eqref{eq:linP} in Appendix~\ref{app:local}: to first order, a gain error does not disturb the value step. Far from the fixed point the terms that are quadratic in the gain error are no longer negligible, and the ratio $\alpha/\eta$ becomes important. This is the subject of the next two sections.
Corollary~\ref{cor:rate} in Appendix~\ref{app:local} gives the convergence rate of the linearization.

\section{Convergence With Fast Policies}\label{sec:fast}
We now start far from the solution, for example at $P_0=0$. We show that the algorithm converges if the policy step is fast enough relative to the value step.
\subsection{Assumption}
\begin{assumption}\label{as}
$Q\succ0$, $R\succ0$, and the GARE has a solution in $\cD\cap\{P\succeq0\}$. The smallest such solution, denoted $\Ps$, satisfies $\rho(\As)<1$.
\end{assumption}
Here ``smallest'' refers to the order $\preceq$. If the GARE has a positive semidefinite solution in $\cD$, it has a least such solution, by Proposition~\ref{prop:least} in Appendix~\ref{app:least}. Schur stability of the corresponding closed loop is a separate assumption.

\subsection{Admissible initial values}
The GARE can have several solutions, and value iteration from a large $P_0$ need not converge to $\Ps$. We therefore need an upper bound on $P_0$. The following definition describes suitable upper bounds.

\begin{definition}\label{def:ceil}
A matrix $\bar P\in\cD$ with $\bar P\succeq\Ps$ is a \emph{ceiling} if $\T(\bar P)\prec\bar P$ and $\Ps$ is the only GARE solution in $[\Ps,\bar P]$.
\end{definition}
The condition $\T(\bar P)\prec\bar P$ says that value iteration moves downward from $\bar P$, and the second condition says that $\Ps$ is the only solution it can meet on the way. Under Assumption~\ref{as}, a ceiling always exists (Lemma~\ref{lem:ceil} in Appendix~\ref{app:ceil}).
The theorem below allows all $P_0\in[0,\bar P]$. Since a ceiling satisfies $\bar P\succeq\Ps$, this always includes the interval $[0,\Ps]$. The interval $[0,\bar P]$ can be much larger; see Proposition~\ref{prop:ceilrange} in Appendix~\ref{sec:second}.

\subsection{Main result}
\begin{restatable}{theorem}{restateglobal}\label{thm:global}
Let Assumption~\ref{as} hold, let $\bar P$ be a ceiling, and fix $\sigma>0$ and a bound on $\norm{G_0}$. There exist $\bar\eta,\kappa,\omega,C>0$ such that, for all $\eta\in(0,\bar\eta]$ and all $\alpha\in(0,1]$ with $\alpha\le\kappa\eta$, every run of Algorithm~\ref{alg} with $P_0\in[0,\bar P]$ and $G_0$ within this bound remains in $\cD$ and satisfies
\begin{equation}\label{eq:main}
\norm{P_k-\Ps}+\norm{K_k-K^\star}+\norm{L_k-L^\star}\le C(1-\omega\alpha)^k .
\end{equation}
\end{restatable}
The order of the quantifiers is important. The bounds $\bar\eta$ and $\kappa$ depend on the system, on $\sigma$, on $\bar P$ and on the bound for $\norm{G_0}$, but not on the step sizes. The choice $P_0=0$ is always allowed, and $A-BK_0$ need not be stable.

\subsection{Overview of the proof}\label{sec:overview}
The complete proof is given in Appendix~\ref{app:fast}. Here we describe its main steps.
Suppose first that the gains were exactly $\Gamma(P_k)$. Then, by Lemma~\ref{lem:basic}(i), the value step would be $P_{k+1}=(1-\alpha)P_k+\alpha\T(P_k)$. This step preserves the order $\preceq$, because $\T$ is monotone. The true gains differ from $\Gamma(P_k)$ by the policy error $E_k=G_k-\Gamma(P_k)$. The proof first makes the policy error small, then the value error, and finally treats both together near $\Ps$. It has four parts.
\begin{enumerate}
\item \emph{The policy error becomes small.} The policy step reduces $\|E_k\|_W$, where $\|\cdot\|_W$ is a weighted norm, by a factor $1-c\eta$ with $c>0$. The change of $P_k$ adds a term of order $\alpha$ (Lemma~\ref{lem:ineq}). If $\alpha/\eta$ is small, the policy error falls below any prescribed level $\varepsilon$ after $O(1/\eta)$ iterations. In this time $P_k$ changes only by an amount of order $\alpha/\eta$, so it stays in an interval slightly larger than $[0,\bar P]$ (Lemma~\ref{lem:small}).
\item \emph{Distance and residual.} On this interval, $\Ps$ is the only GARE solution, and $\norm{P-\Ps}$ is at most a constant times the residual $\norm{P-\T(P)}$ (Lemma~\ref{lem:residual}).
\item \emph{Comparison with monotone sequences.} A small policy error perturbs the value step only slightly. The iterates $P_k$ then lie between an increasing and a decreasing sequence. These sequences are bounded, so the sum of their increments is bounded, and one of their first $j$ increments is of order $1/j$. By part~2, both sequences, and hence $P_k$, come close to $\Ps$ after $O(1/\alpha)$ iterations (Lemma~\ref{lem:mono}).
\item \emph{Linear convergence near $\Ps$.} Since $\rho(\As)<1$, the operator $\T$ is a contraction near $\Ps$ in a suitable norm. A weighted sum of the value error and the policy error then decreases by a factor $1-\omega\alpha$ in every iteration.
\end{enumerate}

\section{Are the Conditions Necessary?}\label{sec:necessary}
Theorem~\ref{thm:global} has two main conditions: $P_0$ must lie in $[0,\bar P]$ for a ceiling $\bar P$, and $\alpha/\eta$ must be small. We show with scalar examples that neither can simply be dropped. If $P_0$ is too large, the algorithm can get stuck at a wrong solution (Proposition~\ref{prop:second}). If $\alpha/\eta$ is too large, it can diverge (Theorem~\ref{thm:div}).
The proofs are given in Appendix~\ref{app:necessary}.
\subsection{The condition on \texorpdfstring{$P_0$}{P0}: a second equilibrium}
The spectral comparison below follows from the Riccati identity in Lemma~\ref{lem:basic}(iii) in Appendix~\ref{sec:steps} \cite{FerranteWimmer}. The algorithmic consequence comes from combining it with the Jacobian in Theorem~\ref{thm:local}. In Proposition~\ref{prop:second}, $\Ps$ is any GARE solution in $\cD$ with $\rho(\As)<1$. The proposition shows that there is at most one such solution. So under Assumption~\ref{as} it is the least solution $\Ps$ of that assumption.
\begin{restatable}{proposition}{restatesecond}\label{prop:second}
Let $\Ps\in\cD$ be a GARE solution with $\rho(\As)<1$. Every other GARE solution $P'\in\cD$ satisfies
\begin{equation*}
\rho(\As)\rho(A_{P'})\ge1,\qquad\text{and hence}\qquad \rho(A_{P'})>1 .
\end{equation*}
Consequently, $(P',\Gamma(P'))$ is an unstable fixed point of Algorithm~\ref{alg} for every choice of step sizes. Such solutions with $P'\succeq0$ exist, so Algorithm~\ref{alg} need not converge to $(\Ps,\Gamma(\Ps))$ from every initial point with $P_0\in\cD$, $P_0\succeq0$.
\end{restatable}
Proposition~\ref{prop:ceilrange} in Appendix~\ref{sec:second} shows how large a ceiling can be in a scalar example with two positive solutions.

\subsection{The condition on \texorpdfstring{$\alpha/\eta$}{alpha/eta}: divergence with a fast value step}
Theorem~\ref{thm:global} requires $\alpha/\eta$ to be small. We now consider the opposite case, in which $\eta/\alpha$ is small, and start from zero, which is the most natural initial point.
\begin{restatable}{theorem}{restatediv}\label{thm:div}
Let $x_t$, $u_t$ and $w_t$ be scalars with $q>0$, $r>0$, $\gamma>0$, $a>1$ and $b,d>0$, and suppose
\begin{equation}\label{eq:chi}
\sigma d^2>b^2 .
\end{equation}
Let $\alpha\in(0,1]$ and let $\eta>0$ satisfy
\begin{equation}\label{eq:divstep}
\eta\le\min\Bigl\{\frac1{2r},\,\frac1{2\sigma\gamma^2}\Bigr\}\qquad\text{and}\qquad
\frac\eta\alpha\le\frac{(a-1)^2(\sigma d^2-b^2)}{4a^2\sigma^2d^2\gamma^2} .
\end{equation}
Then Algorithm~\ref{alg} started at $P_0=K_0=L_0=0$ satisfies
\begin{equation}\label{eq:divgrow}
P_{k+1}\ge\bigl(1+\alpha(a-1)\bigr)P_k+\alpha q\qquad\text{for all }k\ge0 .
\end{equation}
In particular, $P_k\to\infty$ with at least geometric growth. This holds whether or not the GARE has a solution $\Ps\in\cD$ with $\rho(\As)<1$.
\end{restatable}
The bounds in \eqref{eq:divstep} are sufficient and not sharp.

\emph{Why the iterates diverge.} With both gains held at zero, the update would be $P_{k+1}=[1+\alpha(a^2-1)]P_k+\alpha q$. The corresponding infinite-horizon cost is infinite for every $x_0\ne0$. When $\eta/\alpha$ is small, the value iterate can reach a large finite level while both gains are still small. The leading contributions of the controller and the disturbance to the change in the closed-loop coefficient then have opposite signs and magnitudes proportional to $b^2$ and $\sigma d^2$, respectively. Under \eqref{eq:chi}, the disturbance contribution dominates in the invariant region of Lemma~\ref{lem:region} in Appendix~\ref{app:div}.

The positive signs in the theorem are no restriction. Replacing $(b,K)$ by $(-b,-K)$, $(d,L)$ by $(-d,-L)$, or $(a,K,L)$ by $(-a,-K,-L)$ leaves the $P$-iterates unchanged, so the result covers all $|a|>1$ and $b,d\neq0$.

The next example shows both behaviors for the same system.
\begin{restatable}{corollary}{restatecor}\label{cor}
For $(a,b,d,q,r,\gamma)=(1.2,1,1.5,1,1,4)$ and $\sigma=1$, Assumption~\ref{as} holds with $\Ps\approx2.073$ and $\As\approx0.431$. Started from $P_0=K_0=L_0=0$, Algorithm~\ref{alg} converges linearly to $\Ps$ if $\eta$ and $\alpha/\eta$ are small, and diverges if $\eta$ and $\eta/\alpha$ are small.
\end{restatable}
In this game, exact value iteration converges to $\Ps$ from every $P_0\in[0,\gamma^2/d^2)$ (Proposition~\ref{prop:vi} in Appendix~\ref{app:cor}). The divergence therefore arises from the interaction of the value step with inexact gains. Condition \eqref{eq:chi} is not necessary for divergence: Proposition~\ref{prop:reverse} in Appendix~\ref{app:cor} gives a game with $\sigma d^2<b^2$ in which the iterates diverge.

\subsection{Does a stabilizing initial pair suffice?}
Theorem~\ref{thm:div} starts from an unstable closed loop. One might therefore attribute divergence to the infinite cost of the initial policies. The next example has a finite initial cost. Here the disturbance penalty drives the value estimate in the opposite direction.

\begin{restatable}{proposition}{restatestable}\label{prop:stable-start}
Let $(a,b,d,q,r,\gamma)=(2,1,1,1,1,8)$, $\sigma=1/64$, and $(P_0,K_0,L_0)=(0,5/2,1)$. Assumption~\ref{as} holds. Both $a-bK_0$ and $a-bK_0+dL_0$ are Schur stable, and the initial controller has $\ell_2$-gain less than $\gamma$. Nevertheless, for every $0<\alpha\le1$ and $0<\eta/\alpha\le 1/100$, Algorithm~\ref{alg} satisfies $P_k\to-\infty$.
\end{restatable}
The cost matrix $P_{G_0}$ of this pair, defined by \eqref{eq:PG}, lies outside $\cD$, even though $P_0=0\in\cD$ (Remark~\ref{rem:PG0} in Appendix~\ref{app:stable}). Thus initial stability and disturbance attenuation alone do not suffice. Theorem~\ref{thm:global} guarantees convergence from this same initial point for sufficiently small $\eta$ and $\alpha/\eta$.

\emph{Comparison with stability results for policy gradients.} K.~Zhang \emph{et al.} \cite{ZhangRARL} show that adversarial learning can lose stability and give a double-loop method that preserves robust stability from suitable initial controllers. Y.~Zhang \emph{et al.} \cite{ZhangNAC} analyze a nested natural actor--critic method for robust LQ games. Th\"ommes \emph{et al.} \cite{Thommes} study how preconditioning affects the stability of policy gradient flows in general-sum LQ games. Proposition~\ref{prop:stable-start} concerns a different mechanism. Even with the initial gain bound satisfied, repeated Bellman updates at changing gains can drive the value estimate outside $\cD$, and the subsequent discrete updates can send it to $-\infty$.

\section{Numerical Example}\label{sec:num}
\begin{figure}[tb]
\centering\includegraphics[width=.98\textwidth]{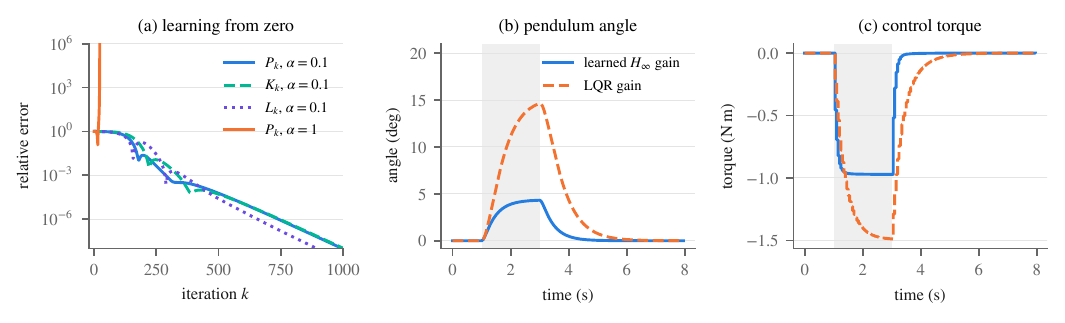}
\caption{Inverted pendulum. (a) Relative errors of the iterates of Algorithm~\ref{alg} from zero with $\eta=0.01$ and $\sigma=1$. (b), (c) Response of the nonlinear model \eqref{eq:pend} to a tip force of $0.5$~N between $1$~s and $3$~s (shaded).}
\label{fig:pend}
\end{figure}
We apply Algorithm~\ref{alg} to a pendulum that is balanced upright by a motor torque $u$ at the pivot while a horizontal force $w$ acts at the tip. With the angle $\phi$ from the upright position,
\begin{equation}\label{eq:pend}
\ddot\phi=\frac g\ell\sin\phi+\frac{u}{m\ell^2}+\frac{w\cos\phi}{m\ell},
\end{equation}
where $m=0.2$~kg, $\ell=1.5$~m and $g=9.81$~m/s$^2$. Linearizing at $\phi=0$ and discretizing exactly with a sampling time of $0.05$~s gives, for the state $x=(\phi,\dot\phi)$,
\begin{equation*}
A=\begin{bmatrix}1.0082&0.0501\\0.3279&1.0082\end{bmatrix},\quad B=\begin{bmatrix}0.0028\\0.1114\end{bmatrix},\quad D=\ell B .
\end{equation*}
We take $Q=I$, $R=1$, $\gamma=2$ and start from $P_0=0$, $K_0=0$, $L_0=0$. These gains are not stabilizing, because $\rho(A)\approx1.136$.

Figure~\ref{fig:pend}(a) shows the relative errors in the Frobenius norm for $\eta=0.01$ and $\sigma=1$. With $\alpha=0.1$, the errors of $P_k$ and $G_k$ are both below $10^{-6}$ for the first time at iteration 741, and the gains converge to $K^\star\approx(12.76,\,5.14)$ and $L^\star\approx(4.78,\,1.93)$. With $\alpha=1$, the error of $P_k$ exceeds $10^8$ at iteration 24. So a value step that is too fast for the policy step destroys convergence, as Theorem~\ref{thm:div} shows for scalar games.

Figure~\ref{fig:pend}(b) and (c) compare the learned gain with the LQR gain for the same $Q$ and $R$, which ignores $w$. In the simulation of \eqref{eq:pend}, the learned gain reduces the peak angle from $14.7^\circ$ to $4.3^\circ$ and the peak torque from $1.49$~N$\,$m to $0.97$~N$\,$m. For the linear model, the $\ell_2$-gain from $w$ to $(x,u)$, estimated on a frequency grid, is $1.96$ for the learned gain and $3.18$ for the LQR gain. The first value is consistent with the bound $\gamma=2$.

\section{Conclusion}\label{sec:concl}
We studied a single-loop policy gradient method for the discrete-time $H_\infty$ problem and asked how fast the value step and the policy step should be. Near the solution the answer is simple: every $\alpha\in(0,1]$ works if $\eta$ is small. Far from the solution the ratio $\alpha/\eta$ matters. Under Assumption~\ref{as}, if both $\eta$ and $\alpha/\eta$ are sufficiently small, the method converges linearly from $P_0=0$ for any initial gains in a prescribed bounded set. If $\alpha/\eta$ is large, the method can diverge, even for scalar games in which exact value iteration converges. Proposition~\ref{prop:stable-start} shows that initial closed-loop stability and an initial controller meeting the gain bound do not preclude divergence.

Several questions remain open. The proof establishes existence of $\kappa$ without giving a practical rule for choosing it. The divergence proofs concern scalar systems. For a fast value step, a more specific question is whether further restrictions on the initial pair, such as $P_{G_0}\succeq0$ and $P_{G_0}\in\cD$ in addition to stability, ensure convergence from $P_0=0$. Finally, replacing the value step by temporal-difference learning would require an analysis of sampling errors. Another direction is to extend the analysis from the $H_\infty$ problem to dissipative control with a general quadratic supply rate, which includes passivity as a special case. The convergence proof for $P_0=0$ uses $\T(0)=Q\succ0$, and the corresponding condition need not hold for a general supply rate. Which initial value matrices and step sizes ensure convergence in that setting is left for future work.

\section*{Use of AI Tools}
The author developed the core ideas, proposed the algorithm, articulated the motivation, and formulated the research questions. The author contributed substantially at every stage and used Claude (Anthropic) and GPT (OpenAI) extensively, but not exclusively, for proofs, writing, and simulations. The author takes full responsibility for the paper.

\appendix
\section{Properties of the Two Steps}\label{sec:steps}
This appendix studies the two steps of Algorithm~\ref{alg} separately. Lemma~\ref{lem:basic} describes the value step: it compares the one-step cost $F(P,G)$ with the Riccati operator $\T(P)$ and shows that $\T$ is monotone. Lemma~\ref{lem:gda} describes the policy step: for fixed $P\in\cD$ and a sufficiently small policy step, the gain moves toward $\Gamma(P)$. All later proofs use these two lemmas.
\subsection{Elementary facts}
The proofs use the following simple facts.
\begin{fact}\label{f:1}
If $X\preceq Y$, then $Z^\top XZ\preceq Z^\top YZ$ for every $Z$ of compatible size.
\end{fact}
\begin{proof}
For every vector $v$,
\begin{equation*}
v^\top Z^\top(Y-X)Zv=(Zv)^\top(Y-X)(Zv)\ge0 .
\end{equation*}
\end{proof}
\begin{fact}\label{f:2}
For $X\in\Sn$, $-\norm XI\preceq X\preceq\norm XI$. Conversely, if $-sI\preceq X\preceq sI$ with $s\ge0$, then $\norm X\le s$.
\end{fact}
\begin{proof}
We have $|v^\top Xv|\le\|v\|_2\|Xv\|_2\le\norm X\,v^\top v$ for every $v$, which is the first claim. If $-sI\preceq X\preceq sI$, then all eigenvalues of $X$ lie in $[-s,s]$, which is the second claim.
\end{proof}
\begin{fact}\label{f:3}
If $X_0\preceq X_1\preceq X_2\preceq\cdots\preceq Y$, then $X_j$ converges. The same holds for decreasing sequences bounded from below.
\end{fact}
\begin{proof}
For each fixed $v$ the numbers $v^\top X_jv$ are nondecreasing in $j$ and bounded by $v^\top Yv$, so they converge. Every entry of $X_j$ is a combination of such numbers, because with the unit vectors $e_i$,
\begin{equation*}
(X_j)_{il}=e_i^\top X_je_l=\tfrac12\bigl[(e_i+e_l)^\top X_j(e_i+e_l) -e_i^\top X_je_i-e_l^\top X_je_l\bigr].
\end{equation*}
Hence every entry converges. For a decreasing sequence, apply this to $-X_j$.
\end{proof}
\begin{fact}\label{f:4}
If $\rho(Z)<1$, then there are $C>0$ and $\beta\in(0,1)$ with $\norm{Z^j}\le C\beta^j$ for all $j\ge0$. In particular $Z^j\to0$. Moreover, the series $X=\sum_{j\ge0}(Z^\top)^jZ^j$ converges, $X\succeq I$, and $Z^\top XZ=X-I$.
\end{fact}
\begin{proof}
The first claim follows from $\lim_{j\to\infty}\norm{Z^j}^{1/j}=\rho(Z)$: take any $\beta$ with $\rho(Z)<\beta<1$. The series converges, because the norm of its $j$th term is at most $C^2\beta^{2j}$. Its term for $j=0$ is $I$ and all other terms are positive semidefinite, so $X\succeq I$. Finally, shifting the index by one,
\begin{equation*}
Z^\top XZ=\sum_{j\ge0}(Z^\top)^{j+1}Z^{j+1}=\sum_{j\ge1}(Z^\top)^jZ^j=X-I .
\end{equation*}
\end{proof}
\begin{fact}\label{f:6}
Every interval $[X,Y]$ is convex and compact. A continuous function on a compact set is bounded and attains its minimum and maximum. A continuously differentiable function on a compact convex set is Lipschitz, that is, the norm of the difference of two of its values is at most a constant times the distance of the two arguments.
\end{fact}
\begin{proof}
The interval is convex and closed because it is defined by the two affine inequalities $Z-X\succeq0$ and $Y-Z\succeq0$. It is bounded because $0\preceq Z-X\preceq Y-X$ and Fact~\ref{f:2} give $\norm{Z-X}\le\norm{Y-X}$. The other two claims are standard.
\end{proof}

For $P\in\cD$, write $H=H(P)$ in blocks, where
\begin{equation}\label{eq:Hblocks}
\begin{split}
&H_{11}=R+B^\top PB\succ0,\qquad H_{12}=B^\top PD,\\
&H_{22}=D^\top PD-\gamma^2I\prec0 .
\end{split}
\end{equation}
The two signs are the two conditions in the definition \eqref{eq:dom} of $\cD$.
\begin{lemma}\label{lem:inv}
If $P\in\cD$, then $H(P)$ is invertible. Consequently, $\Gamma(P)$, $A_P$ and $\T(P)$ in \eqref{eq:Gamma} are well defined, and they are smooth functions of $P$ on the open set $\cD$.
\end{lemma}
\begin{proof}
Suppose $H\bigl[\begin{smallmatrix}u\\w\end{smallmatrix}\bigr]=0$, that is,
\begin{equation*}
H_{11}u+H_{12}w=0,\qquad H_{12}^\top u+H_{22}w=0 .
\end{equation*}
Multiply the first equation from the left by $u^\top$ and the second by $w^\top$:
\begin{equation*}
u^\top H_{11}u+u^\top H_{12}w=0,\qquad w^\top H_{12}^\top u+w^\top H_{22}w=0 .
\end{equation*}
The numbers $u^\top H_{12}w$ and $w^\top H_{12}^\top u$ are equal, because a real number equals its transpose. Subtracting the second equation from the first therefore gives
\begin{equation*}
\underbrace{u^\top H_{11}u}_{\ge0}+\underbrace{w^\top(-H_{22})w}_{\ge0}=0 .
\end{equation*}
Both terms must be zero. Since $H_{11}\succ0$ and $-H_{22}\succ0$, it follows that $u=0$ and $w=0$. So the only solution of $Hz=0$ is $z=0$, and the square matrix $H(P)$ is invertible. The entries of $\Gamma(P)$, $A_P$ and $\T(P)$ are rational functions of the entries of $P$ with nonzero denominators, so they are smooth functions of $P\in\cD$. The set $\cD$ is open, because positive definiteness is preserved under small changes of a matrix.
\end{proof}

\subsection{The value step}
The next lemma is the basis of all later proofs. Part (i) says that the one-step cost of a gain $G$ equals $\T(P)$ plus a term that is quadratic in the gain error $G-\Gamma(P)$. Part (ii) says that a larger matrix $P$ gives a larger $\T(P)$. The two-point identity in part (iii) is the real, zero-cross-term case of the Riccati residual identity of Ferrante and Wimmer \cite[Lemma~2.2, eq.~(2.3)]{FerranteWimmer}. Their residual is $P-\T(P)$ with our data. We include a direct proof to make the dependence on the two closed-loop matrices explicit.
\begin{lemma}\label{lem:basic}
Let $P,P_1,P_2\in\cD$.
\begin{enumerate}
\item[(i)] $F(P,G)=\T(P)+(G-\Gamma(P))^\top H(P)(G-\Gamma(P))$.
\item[(ii)] If $P_1\preceq P_2$, then $\T(P_1)\preceq\T(P_2)$, and $[P_1,P_2]\subset\cD$.
\item[(iii)] $\T(P_1)-\T(P_2)=A_{P_1}^\top(P_1-P_2)A_{P_2}$. In particular, the derivative of $\T$ at $P$ in the direction $X$ is $A_P^\top XA_P$.
\end{enumerate}
\end{lemma}
\begin{proof}
\emph{Part (i).} We complete the square in $G$. We omit the argument $P$ of $H$ and $\Gamma$. Expand the last term of \eqref{eq:F}:
\begin{equation*}
(A-\Bb G)^\top P(A-\Bb G)=A^\top PA-A^\top P\Bb G-G^\top\Bb^\top PA+G^\top\Bb^\top P\Bb G .
\end{equation*}
Add $Q+G^\top\Rb G$. The two terms that are quadratic in $G$ combine to $G^\top(\Rb+\Bb^\top P\Bb)G=G^\top HG$, by the definition $H=\Rb+\Bb^\top P\Bb$. Hence
\begin{equation}\label{eq:Fexp}
F(P,G)=Q+A^\top PA-A^\top P\Bb G-G^\top\Bb^\top PA+G^\top HG .
\end{equation}
On the other hand, the definition $\Gamma=H^{-1}\Bb^\top PA$ in \eqref{eq:Gamma} gives
\begin{equation}\label{eq:HGamma}
H\Gamma=\Bb^\top PA,\qquad \Gamma^\top H=A^\top P\Bb,
\end{equation}
where the second equation is the transpose of the first ($H$ and $P$ are symmetric). It follows that
\begin{align*}
(G-\Gamma)^\top H(G-\Gamma)&=G^\top HG-G^\top H\Gamma-\Gamma^\top HG+\Gamma^\top H\Gamma\\
&=G^\top HG-G^\top\Bb^\top PA-A^\top P\Bb G +A^\top P\Bb H^{-1}\Bb^\top PA .
\end{align*}
In the last term we used $\Gamma^\top H\Gamma=(A^\top P\Bb)(H^{-1}\Bb^\top PA)$. Subtract this from \eqref{eq:Fexp}. The three terms containing $G$ cancel, and
\begin{equation*}
F(P,G)-(G-\Gamma)^\top H(G-\Gamma)=Q+A^\top PA-A^\top P\Bb H^{-1}\Bb^\top PA .
\end{equation*}
By \eqref{eq:Gamma} the right-hand side is $\T(P)$. This proves (i). Setting $G=\Gamma(P)$ gives the special case
\begin{equation}\label{eq:FGamma}
F(P,\Gamma(P))=\T(P).
\end{equation}

\emph{Part (ii), inclusion.} Let $P_1\preceq P\preceq P_2$. By Fact~\ref{f:1} with $Z=B$ and with $Z=D$, we have $B^\top PB\succeq B^\top P_1B$ and $D^\top PD\preceq D^\top P_2D$. Hence
\begin{equation*}
\begin{split}
R+B^\top PB&\succeq R+B^\top P_1B\succ0,\\
\gamma^2I-D^\top PD&\succeq\gamma^2I-D^\top P_2D\succ0 .
\end{split}
\end{equation*}
The strict inequalities hold because $P_1\in\cD$ and $P_2\in\cD$. By \eqref{eq:dom}, $P\in\cD$.

\emph{Part (ii), monotonicity.} The idea is to compare $\T(P_1)$ and $\T(P_2)$ through one common gain. Let $K_i$ and $-L_i$ be the two blocks of $\Gamma(P_i)$. Consider the mixed gain $G$ with blocks $K_2$ and $-L_1$, which combines the controller of $P_2$ with the disturbance of $P_1$. Then
\begin{equation*}
\begin{split}
G-\Gamma(P_2)&=\begin{bmatrix}K_2-K_2\\-L_1+L_2\end{bmatrix}=\begin{bmatrix}0\\L_2-L_1\end{bmatrix},\\
G-\Gamma(P_1)&=\begin{bmatrix}K_2-K_1\\-L_1+L_1\end{bmatrix}=\begin{bmatrix}K_2-K_1\\0\end{bmatrix}.
\end{split}
\end{equation*}
Insert these into part (i). Because one block of each difference is zero, only one diagonal block of $H$ survives in each case:
\begin{align*}
F(P_2,G)&=\T(P_2)+(L_2-L_1)^\top H_{22}(P_2)(L_2-L_1)\\
&\preceq\T(P_2),\\
F(P_1,G)&=\T(P_1)+(K_2-K_1)^\top H_{11}(P_1)(K_2-K_1)\\
&\succeq\T(P_1).
\end{align*}
The inequalities hold because $H_{22}(P_2)\prec0$ and $H_{11}(P_1)\succ0$ by \eqref{eq:Hblocks}. Next, in \eqref{eq:F} the terms $Q+G^\top\Rb G$ do not depend on $P$, so they cancel in the following difference. With Fact~\ref{f:1} and $P_2-P_1\succeq0$,
\begin{equation*}
F(P_2,G)-F(P_1,G)=(A-\Bb G)^\top(P_2-P_1)(A-\Bb G)\succeq0 .
\end{equation*}
Chaining the three relations,
\begin{equation*}
\T(P_1)\preceq F(P_1,G)\preceq F(P_2,G)\preceq\T(P_2).
\end{equation*}

\emph{Part (iii), an equation for $\Gamma(P)$.} For $P\in\cD$, insert $H(P)=\Rb+\Bb^\top P\Bb$ into the first equation of \eqref{eq:HGamma}. It reads
\begin{equation*}
\Rb\,\Gamma(P)+\Bb^\top P\Bb\,\Gamma(P)=\Bb^\top PA ,
\end{equation*}
and moving the second term to the right gives
\begin{equation}\label{eq:stat}
\Rb\,\Gamma(P)=\Bb^\top P(A-\Bb\,\Gamma(P))=\Bb^\top PA_P .
\end{equation}

\emph{Part (iii), two formulas for $\T$.} Transposing \eqref{eq:stat} yields $\Gamma(P)^\top\Rb-A_P^\top P\Bb=0$. Hence, for \emph{any} $G$,
\begin{equation}\label{eq:indep}
\Gamma(P)^\top\Rb G+A_P^\top P(A-\Bb G)=A_P^\top PA+\underbrace{\bigl(\Gamma(P)^\top\Rb-A_P^\top P\Bb\bigr)}_{=0}G=A_P^\top PA .
\end{equation}
The value does not depend on $G$. First choose $G=\Gamma(P)$, so that $A-\Bb G=A_P$. By \eqref{eq:FGamma}, the definition \eqref{eq:F} of $F$, and \eqref{eq:indep},
\begin{equation}\label{eq:TAPA}
\begin{split}
\T(P)=F(P,\Gamma(P))&=Q+\Gamma(P)^\top\Rb\,\Gamma(P)+A_P^\top PA_P\\
&=Q+A_P^\top PA .
\end{split}
\end{equation}
Now take $P=P_1$ and choose $G=\Gamma(P_2)$ in \eqref{eq:indep} instead, so that $A-\Bb G=A_{P_2}$. Then $A_{P_1}^\top P_1A=\Gamma(P_1)^\top\Rb\,\Gamma(P_2)+A_{P_1}^\top P_1A_{P_2}$, and \eqref{eq:TAPA} for $P=P_1$ becomes
\begin{equation}\label{eq:TP1}
\T(P_1)=Q+\Gamma(P_1)^\top\Rb\,\Gamma(P_2)+A_{P_1}^\top P_1A_{P_2} .
\end{equation}
Exchanging the roles of $P_1$ and $P_2$ gives $\T(P_2)=Q+\Gamma(P_2)^\top\Rb\,\Gamma(P_1)+A_{P_2}^\top P_2A_{P_1}$. We transpose this equation. Since $\T(P_2)$, $Q$, $\Rb$ and $P_2$ are symmetric,
\begin{equation}\label{eq:TP2}
\T(P_2)=Q+\Gamma(P_1)^\top\Rb\,\Gamma(P_2)+A_{P_1}^\top P_2A_{P_2} .
\end{equation}
Subtracting \eqref{eq:TP2} from \eqref{eq:TP1} gives $\T(P_1)-\T(P_2)=A_{P_1}^\top(P_1-P_2)A_{P_2}$.

\emph{Part (iii), derivative.} Take $P_1=P+\varepsilon X$ and $P_2=P$ in the identity just proved. For small $\varepsilon$ the matrix $P_1$ lies in the open set $\cD$. Then $P_1-P_2=\varepsilon X$ and
\begin{equation*}
\frac{\T(P+\varepsilon X)-\T(P)}{\varepsilon}=A_{P+\varepsilon X}^\top XA_P\ \xrightarrow[\varepsilon\to0]{}\ A_P^\top XA_P ,
\end{equation*}
because $A_P$ depends continuously on $P\in\cD$.
\end{proof}

\subsection{Consequences of Lemma~\ref{lem:basic}}\label{sec:conseq}
Lemma~\ref{lem:onestep} and Proposition~\ref{prop:gare} prove the statements on the GARE solution made in Section~\ref{sec:problem}.

\begin{lemma}\label{lem:onestep}
Let $\Ps\succeq0$ solve the GARE in $\cD$, and let $K^\star$ and $-L^\star$ be the two blocks of $\Gamma(\Ps)$. If $u_t=-K^\star x_t$ and $w_t$ is arbitrary, then
\begin{equation}\label{eq:onestep}
x_t^\top Qx_t+u_t^\top Ru_t-\gamma^2\|w_t\|_2^2+x_{t+1}^\top\Ps x_{t+1}=x_t^\top\Ps x_t+(w_t-L^\star x_t)^\top H_{22}(\Ps)(w_t-L^\star x_t) .
\end{equation}
\end{lemma}
\begin{proof}
The computation in part (i) of Lemma~\ref{lem:basic} remains valid if $-Gx_t$ is replaced by an arbitrary vector $z_t=\bigl[\begin{smallmatrix}u_t\\w_t\end{smallmatrix}\bigr]$. Indeed, $x_{t+1}=Ax_t+\Bb z_t$, and expanding as in \eqref{eq:Fexp} and using \eqref{eq:HGamma} gives
\begin{align*}
x_t^\top Qx_t+z_t^\top\Rb z_t+x_{t+1}^\top\Ps x_{t+1}&=x_t^\top(Q+A^\top\Ps A)x_t+2x_t^\top A^\top\Ps\Bb z_t+z_t^\top H(\Ps)z_t\\
&=x_t^\top\T(\Ps)x_t +\bigl(z_t+\Gamma(\Ps)x_t\bigr)^\top H(\Ps)\bigl(z_t+\Gamma(\Ps)x_t\bigr).
\end{align*}
Here $z_t^\top\Rb z_t=u_t^\top Ru_t-\gamma^2\|w_t\|_2^2$, $\T(\Ps)=\Ps$, and $z_t+\Gamma(\Ps)x_t$ has the blocks $u_t+K^\star x_t$ and $w_t-L^\star x_t$. If the controller uses $u_t=-K^\star x_t$, the first block is zero, and we obtain \eqref{eq:onestep}.
\end{proof}

\begin{proposition}\label{prop:gare}
Let $\Ps\succeq0$ solve the GARE in $\cD$, with $K^\star$ and $L^\star$ as in Lemma~\ref{lem:onestep}.
\begin{enumerate}
\item[(i)] If $x_0=0$ and $u_t=-K^\star x_t$, then, for every $N\ge1$ and every disturbance,
\begin{equation*}
\sum_{t=0}^{N-1}\bigl(x_t^\top Qx_t+u_t^\top Ru_t\bigr)\le\gamma^2\sum_{t=0}^{N-1}\|w_t\|_2^2 .
\end{equation*}
\item[(ii)] If $\rho(\As)<1$, then $A-BK^\star$ is also Schur stable.
\item[(iii)] If $\rho(\As)<1$, then $J(K^\star,L)\le J(K^\star,L^\star)=x_0^\top\Ps x_0\le J(K,L^\star)$ for all gains $K$ and $L$ for which the pairs $(K^\star,L)$ and $(K,L^\star)$ are admissible.
\end{enumerate}
\end{proposition}
\begin{proof}
\emph{Part (i).} The last term of \eqref{eq:onestep} is not positive, because $H_{22}(\Ps)\prec0$ by \eqref{eq:Hblocks}. Hence
\begin{equation*}
x_t^\top Qx_t+u_t^\top Ru_t-\gamma^2\|w_t\|_2^2\le x_t^\top\Ps x_t-x_{t+1}^\top\Ps x_{t+1} .
\end{equation*}
Sum over $t=0,\dots,N-1$. On the right all intermediate terms cancel, and only $x_0^\top\Ps x_0-x_N^\top\Ps x_N$ remains. For $x_0=0$ the first of these terms is zero, and $x_N^\top\Ps x_N\ge0$ because $\Ps\succeq0$. Therefore
\begin{equation*}
\sum_{t=0}^{N-1}\bigl(x_t^\top Qx_t+u_t^\top Ru_t\bigr)\le\gamma^2\sum_{t=0}^{N-1}\|w_t\|_2^2 .
\end{equation*}
This is part (i).

\emph{Part (ii).} The matrix $A-BK^\star$ describes the closed loop without disturbance. Set $w_t=0$ in \eqref{eq:onestep}. Then $u_t=-K^\star x_t$ and $x_{t+1}=(A-BK^\star)x_t$ for an arbitrary $x_t$, so \eqref{eq:onestep} is the matrix identity
\begin{equation*}
Q+K^{\star\top}RK^\star+(A-BK^\star)^\top\Ps(A-BK^\star)=\Ps+L^{\star\top}H_{22}(\Ps)L^\star .
\end{equation*}
Let $(A-BK^\star)v=\lambda v$ with a complex vector $v\ne0$. Multiply the identity by $v^*$ from the left and by $v$ from the right. The third term on the left becomes $|\lambda|^2v^*\Ps v$, and rearranging gives
\begin{equation*}
(1-|\lambda|^2)v^*\Ps v
=v^*Qv+(K^\star v)^*R(K^\star v) +(L^\star v)^*(-H_{22}(\Ps))(L^\star v).
\end{equation*}
All three terms on the right are nonnegative. Suppose $|\lambda|\ge1$. Then the left-hand side is at most zero, so both sides are zero and each term on the right is zero. Since $-H_{22}(\Ps)\succ0$, this gives $L^\star v=0$. Then $\As v=(A-BK^\star+DL^\star)v=\lambda v$, so $\lambda$ is an eigenvalue of $\As$ with $|\lambda|\ge1$. This contradicts $\rho(\As)<1$. Hence $|\lambda|<1$ for every eigenvalue.

\emph{Part (iii).} For any admissible pair the closed-loop matrix is Schur stable, so by Fact~\ref{f:4} $\|x_t\|_2\le C\beta^t\|x_0\|_2$ with $\beta<1$. Hence $x_N^\top\Ps x_N\to0$, and the series \eqref{eq:J} converges absolutely.

First let the controller use $K^\star$ and let the disturbance use a gain $L$ such that the pair is admissible. Sum \eqref{eq:onestep} over $t=0,\dots,N-1$, cancel the intermediate terms as above, and let $N\to\infty$:
\begin{equation*}
J(K^\star,L)=x_0^\top\Ps x_0+\sum_{t=0}^\infty x_t^\top(L-L^\star)^\top H_{22}(\Ps) (L-L^\star)x_t\le x_0^\top\Ps x_0 ,
\end{equation*}
with equality at $L=L^\star$. Second, let the disturbance use $L^\star$ and let the controller use a gain $K$ such that the pair is admissible. For this pair $G-\Gamma(\Ps)$ has the blocks $K-K^\star$ and $0$. Lemma~\ref{lem:basic}(i) with $\T(\Ps)=\Ps$ therefore gives, for each $t$,
\begin{equation*}
x_t^\top F(\Ps,G)x_t=x_t^\top\Ps x_t +x_t^\top(K-K^\star)^\top H_{11}(\Ps)(K-K^\star)x_t .
\end{equation*}
By \eqref{eq:F}, $x_t^\top F(\Ps,G)x_t$ is the cost of step $t$ plus $x_{t+1}^\top\Ps x_{t+1}$. Summing over $t$ and letting $N\to\infty$ as before,
\begin{equation*}
J(K,L^\star)-x_0^\top\Ps x_0=\sum_{t=0}^\infty x_t^\top(K-K^\star)^\top H_{11}(\Ps)(K-K^\star)x_t\ge0 .
\end{equation*}
Thus $J(K^\star,L)\le J(K^\star,L^\star)=x_0^\top\Ps x_0\le J(K,L^\star)$ for all admissible unilateral changes.
\end{proof}
In part (iii), finiteness of the signed sum \eqref{eq:J} alone would not ensure that the terminal term $x_N^\top\Ps x_N$ vanishes.

\subsection{The policy step}
\begin{lemma}\label{lem:gerr}
If $P=P_{k+1}\in\cD$, then the policy step \eqref{eq:Gup} satisfies
\begin{equation}\label{eq:Gerr}
G_{k+1}-\Gamma(P)=\bigl(I-2\eta\Lambda H(P)\bigr)\bigl(G_k-\Gamma(P)\bigr).
\end{equation}
\end{lemma}
\begin{proof}
By \eqref{eq:HGamma}, $\Bb^\top PA=H(P)\Gamma(P)$, so \eqref{eq:Gup} reads $G_{k+1}=G_k-2\eta\Lambda H(P)(G_k-\Gamma(P))$. Subtract $\Gamma(P)$ from both sides.
\end{proof}
So the policy step multiplies the gain error by the matrix $I-2\eta\Lambda H(P)$. We show that this makes the error smaller if $\eta$ is small. We measure gain errors in the norm $\|E\|_W=\norm{W^{1/2}E}$ with $W=\diag(I,\sigma^{-1}I)$. For a vector $e$ this means $\|e\|_W^2=e^\top We$. The weight is chosen so that
\begin{equation}\label{eq:WL}
W\Lambda=\diag(I,\sigma^{-1}I)\diag(I,-\sigma I)=\diag(I,-I).
\end{equation}
\begin{lemma}\label{lem:gda}
For every compact subset of $\cD$ there exist $\bar\eta>0$ and $c>0$ with $c\bar\eta\le1/2$ and
\begin{equation}\label{eq:gda}
\|(I-2\eta\Lambda H(P))E\|_W\le(1-c\eta)\|E\|_W
\end{equation}
for all $P$ in this subset, all $E$ and all $\eta\in(0,\bar\eta]$.
\end{lemma}
\begin{proof}
\emph{Step 1: the coupling cancels.} By \eqref{eq:WL}, multiplying $H$ by $W\Lambda=\diag(I,-I)$ changes the sign of its second block row. So for every vector $e$ with blocks $e_1,e_2$,
\begin{align*}
e^\top W\Lambda He&=\begin{bmatrix}e_1\\e_2\end{bmatrix}^\top\begin{bmatrix}H_{11}&H_{12}\\-H_{12}^\top&-H_{22}\end{bmatrix}\begin{bmatrix}e_1\\e_2\end{bmatrix}\\
&=e_1^\top H_{11}e_1+e_1^\top H_{12}e_2-e_2^\top H_{12}^\top e_1-e_2^\top H_{22}e_2\\
&=e_1^\top H_{11}e_1+e_2^\top(-H_{22})e_2 .
\end{align*}
The two mixed terms cancel because the number $e_1^\top H_{12}e_2$ equals its transpose $e_2^\top H_{12}^\top e_1$. By \eqref{eq:Hblocks} the result is positive for $e\ne0$.

The set of all pairs $(P,e)$ with $P$ in the given compact subset and $\|e\|_W=1$ is compact. By Fact~\ref{f:6}, the continuous function $e^\top W\Lambda H(P)e$ has a minimum $c$ on this set, and $c>0$ because the function is positive there. Likewise the continuous function $\|\Lambda H(P)e\|_W^2$ has a finite upper bound $C>0$ on this set. Every $e\ne0$ can be written as $e=\|e\|_We'$ with $\|e'\|_W=1$, and both functions are quadratic in $e$. Hence, for all $e$,
\begin{equation}\label{eq:mu}
e^\top W\Lambda H(P)e\ge c\|e\|_W^2,\qquad\|\Lambda H(P)e\|_W^2\le C\|e\|_W^2 .
\end{equation}

\emph{Step 2: one step for a vector.} We expand the square, using $\|x-y\|_W^2=\|x\|_W^2-2x^\top Wy+\|y\|_W^2$ with $x=e$ and $y=2\eta\Lambda He$, and then apply \eqref{eq:mu}:
\begin{equation*}
\begin{split}
\|e-2\eta\Lambda He\|_W^2&=\|e\|_W^2-4\eta\,e^\top W\Lambda He+4\eta^2\|\Lambda He\|_W^2\\
&\le(1-4c\eta+4C\eta^2)\|e\|_W^2 .
\end{split}
\end{equation*}
Let $\bar\eta=c/(2C)$. For $\eta\le\bar\eta$ we have $4C\eta^2=4C\eta\cdot\eta\le4C\eta\cdot\frac{c}{2C}=2c\eta$. Since $(1-c\eta)^2=1-2c\eta+c^2\eta^2\ge1-2c\eta$, this gives
\begin{equation*}
\|e-2\eta\Lambda He\|_W^2\le(1-2c\eta)\|e\|_W^2\le(1-c\eta)^2\|e\|_W^2 .
\end{equation*}

\emph{Step 3: square roots.} We first check that $1-c\eta>0$. The Cauchy--Schwarz inequality for the vectors $W^{1/2}e$ and $W^{1/2}\Lambda He$ and both parts of \eqref{eq:mu} give, for $e\ne0$,
\begin{equation*}
c\|e\|_W^2\le e^\top W\Lambda He\le\|e\|_W\|\Lambda He\|_W\le\sqrt C\,\|e\|_W^2 ,
\end{equation*}
so $c\le\sqrt C$, that is, $c^2\le C$. Therefore $c\bar\eta=c^2/(2C)\le1/2$ and $1-c\eta\ge1/2>0$ for $\eta\le\bar\eta$. We may now take square roots in Step 2:
\begin{equation*}
\|(I-2\eta\Lambda H)e\|_W\le(1-c\eta)\|e\|_W\qquad\text{for every vector }e .
\end{equation*}

\emph{Step 4: matrices.} For a matrix $E$, we have $\|E\|_W=\max_{\|v\|_2=1}\|Ev\|_W$ by the definition of the spectral norm. Apply Step 3 to $e=Ev$ and take the maximum over $\|v\|_2=1$:
\begin{equation*}
\begin{split}
\|(I-2\eta\Lambda H)E\|_W&=\max_{\|v\|_2=1}\|(I-2\eta\Lambda H)Ev\|_W\\
&\le(1-c\eta)\max_{\|v\|_2=1}\|Ev\|_W\\
&=(1-c\eta)\|E\|_W .
\end{split}
\end{equation*}
This is \eqref{eq:gda}.
\end{proof}

\section{Relation to the Gradient of the Cost \texorpdfstring{$J$}{J}}\label{sec:gradJ}
The policy step uses the gradient of the trace of the one-step cost matrix $F$. We now explain in detail how it is related to the gradient of the infinite-horizon cost $J$ in \eqref{eq:J}, as summarized in Section~\ref{sec:problem}.

\begin{lemma}\label{lem:PG}
Let both players use a fixed gain $G$ with $\rho(A-\Bb G)<1$. Then \eqref{eq:PG} has a unique solution $P_G\in\Sn$, and $J=x_0^\top P_Gx_0$. If $x_0$ is random with $\mathbb E[x_0x_0^\top]=I$, then $\mathbb E[J]=\tr(P_G)$.
\end{lemma}
\begin{proof}
Write $M=A-\Bb G$. Then $x_t=M^tx_0$, and $x_t^\top Qx_t+u_t^\top Ru_t-\gamma^2w_t^\top w_t=x_t^\top(Q+G^\top\Rb G)x_t$. Hence $J=x_0^\top P_Gx_0$ with
\begin{equation*}
P_G=\sum_{t=0}^\infty(M^\top)^t(Q+G^\top\Rb G)M^t .
\end{equation*}
The series converges by Fact~\ref{f:4}. Separating the term for $t=0$ gives $P_G=Q+G^\top\Rb G+M^\top P_GM$, which is \eqref{eq:PG} by the definition \eqref{eq:F} of $F$. The solution is unique, because the difference $Y$ of two solutions satisfies $Y=M^\top YM=\dots=(M^\top)^jYM^j\to0$ by Fact~\ref{f:4}. Finally, if $\mathbb E[x_0x_0^\top]=I$, then $\mathbb E[J]=\mathbb E[\tr(P_Gx_0x_0^\top)]=\tr(P_G)$.
\end{proof}

\begin{proposition}\label{prop:grad}
Let $\rho(A-\Bb G)<1$ and let $x_0$ be random with $\mathbb E[x_0x_0^\top]=I$. Then
\begin{equation}\label{eq:gradJ}
\nabla_G\,\mathbb E[J]=2\bigl(H(P_G)G-\Bb^\top P_GA\bigr)\Sigma ,
\end{equation}
where $\Sigma=\mathbb E\bigl[\sum_{t=0}^\infty x_tx_t^\top\bigr]$ under the gain $G$.
\end{proposition}
\begin{proof}
Let $G'=G+E$ be a second gain, and write $M=A-\Bb G$ and $M'=A-\Bb G'$. The spectral radius is continuous, so $\rho(M')<1$ if $E$ is small. Then $P_{G'}$ exists by Lemma~\ref{lem:PG}. We compute $P_{G'}-P_G$.

\emph{Step 1: change of the gain in $F$.} By \eqref{eq:Fexp} with $P=P_G$, once for $G'=G+E$ and once for $G$, and by $F(P_G,G)=P_G$ from \eqref{eq:PG},
\begin{equation}\label{eq:Fchange}
\begin{split}
F(P_G,G')-P_G&=S+S^\top+E^\top H(P_G)E,\\
S&=E^\top\bigl(H(P_G)G-\Bb^\top P_GA\bigr).
\end{split}
\end{equation}
Here $S$ collects the terms $E^\top H(P_G)G$ and $-E^\top\Bb^\top P_GA$, and $S^\top$ collects their transposes.

\emph{Step 2: an equation for the difference.} By \eqref{eq:PG}, $P_{G'}=F(P_{G'},G')$. In \eqref{eq:F} the first argument appears only in the last term, so $F(P_{G'},G')-F(P_G,G')=M'^\top(P_{G'}-P_G)M'$. Together with \eqref{eq:Fchange},
\begin{equation*}
\begin{split}
P_{G'}-P_G&=\bigl(F(P_{G'},G')-F(P_G,G')\bigr)+\bigl(F(P_G,G')-P_G\bigr)\\
&=M'^\top(P_{G'}-P_G)M'+S+S^\top+E^\top H(P_G)E .
\end{split}
\end{equation*}
We substitute this equation into itself repeatedly. Since $M'^t\to0$ by Fact~\ref{f:4}, the result is
\begin{equation*}
P_{G'}-P_G=\sum_{t=0}^\infty(M'^\top)^t\bigl(S+S^\top+E^\top H(P_G)E\bigr)M'^t .
\end{equation*}

\emph{Step 3: the trace.} Let
\begin{equation*}
\Sigma'=\sum_{t=0}^\infty M'^t(M'^t)^\top,\qquad
\Sigma=\sum_{t=0}^\infty M^t(M^t)^\top=\sum_{t=0}^\infty M^t\,\mathbb E[x_0x_0^\top](M^t)^\top=\mathbb E\Bigl[\sum_{t=0}^\infty x_tx_t^\top\Bigr].
\end{equation*}
Since $\tr((M'^\top)^tXM'^t)=\tr(XM'^t(M'^t)^\top)$ for every $X$,
\begin{equation*}
\tr(P_{G'})-\tr(P_G)=\tr\bigl((S+S^\top)\Sigma'\bigr)+\tr\bigl(E^\top H(P_G)E\,\Sigma'\bigr).
\end{equation*}
The matrix $\Sigma'$ is the unique solution of the linear equation $\Sigma'=I+M'\Sigma'M'^\top$, whose coefficients depend continuously on $E$. So $\Sigma'\to\Sigma$ as $E\to0$. The matrix $S$ is linear in $E$, and the last term is quadratic in $E$. Hence replacing $\Sigma'$ by $\Sigma$ in the first term and dropping the last term causes an error $o(\norm E)$. Since $\Sigma$ is symmetric, $\tr(S^\top\Sigma)=\tr(\Sigma S)=\tr(S\Sigma)$, and therefore
\begin{equation*}
\tr(P_{G'})-\tr(P_G)=2\tr(S\Sigma)+o(\norm E)=2\tr\Bigl(E^\top\bigl(H(P_G)G-\Bb^\top P_GA\bigr)\Sigma\Bigr)+o(\norm E).
\end{equation*}
The gradient is the matrix $\nabla$ for which the first-order change in every direction $E$ equals $\tr(E^\top\nabla)$. By Lemma~\ref{lem:PG}, $\mathbb E[J]=\tr(P_G)$, so this proves \eqref{eq:gradJ}.
\end{proof}

\emph{Comparison with the policy step.} In \eqref{eq:Gup}, $\Lambda$ multiplies the gradient $2(H(P_{k+1})G_k-\Bb^\top P_{k+1}A)$. It differs from \eqref{eq:gradJ} at $G=G_k$ in two ways.
\begin{enumerate}
\item The exact value matrix $P_{G_k}$ is replaced by the current estimate $P_{k+1}$. This avoids solving \eqref{eq:PG} in every iteration.
\item The factor $\Sigma$ is dropped. For LQR, the gradient without this factor is known as the natural policy gradient \cite{Fazel}. Since $\Sigma\succeq I$ is invertible, dropping it while retaining $P_{G_k}$ preserves the zeros of the exact gradient.
\end{enumerate}
Thus \eqref{eq:Gup} uses descent in $K$ and ascent in $L$ for $\tr(F(P_{k+1},G))$ with $P_{k+1}$ fixed. For a stabilizing pair this approximates a natural policy gradient step for $\mathbb E[J]$. The substitution of $P_{k+1}$ for $P_{G_k}$ can reverse either partial gradient direction, so descent or ascent for the corresponding player in $\mathbb E[J]$ is not guaranteed. If $\rho(A-\Bb G_k)\ge1$, the cost can be infinite or undefined and \eqref{eq:gradJ} need not apply. The policy step \eqref{eq:Gup} remains well defined.

\emph{Exact comparison with simultaneous natural policy gradients.} For a stabilizing pair, consider the step \eqref{eq:Gup} with $P_{G_k}$ in place of $P_{k+1}$. By \eqref{eq:gradJ}, for $\sigma=1$ this exact-value step coincides with the simultaneous natural policy gradient update in Algorithm~5 of the full version of \cite{ZhangGames}, with their disturbance gain equal to $-L_k$ in our notation.
\begin{proposition}\label{prop:npg}
Let $G_k$ be a stabilizing pair and let $\sigma>0$. Subtract from $G_{k+1}$ the result of the step \eqref{eq:Gup} with $P_{G_k}$ in place of $P_{k+1}$. The difference is
\begin{equation}\label{eq:npg1}
2\eta\Lambda\Bb^\top(P_{k+1}-P_{G_k})A_k ,
\end{equation}
and
\begin{equation}\label{eq:npg2}
P_{k+1}-P_{G_k}=(1-\alpha)(P_k-P_{G_k})+\alpha A_k^\top(P_k-P_{G_k})A_k .
\end{equation}
\end{proposition}
\begin{proof}
For every $P\in\Sn$, with $A_k=A-\Bb G_k$,
\begin{equation*}
\begin{split}
H(P)G_k-\Bb^\top PA&=\Rb G_k+\Bb^\top P\Bb G_k-\Bb^\top PA\\
&=\Rb G_k-\Bb^\top PA_k .
\end{split}
\end{equation*}
Insert this into \eqref{eq:Gup} once with $P=P_{k+1}$ and once with $P=P_{G_k}$, and subtract. The terms $G_k$ and $\Rb G_k$ cancel, which gives \eqref{eq:npg1}.

The difference $P_{k+1}-P_{G_k}$ follows from \eqref{eq:Pup}. By \eqref{eq:PG}, $P_{G_k}=(1-\alpha)P_{G_k}+\alpha F(P_{G_k},G_k)$. Subtract this from \eqref{eq:Pup}. By \eqref{eq:F}, $F(P_k,G_k)-F(P_{G_k},G_k)=A_k^\top(P_k-P_{G_k})A_k$, which gives \eqref{eq:npg2}.
\end{proof}
Even at $\alpha=1$, a single Bellman step generally leaves a nonzero evaluation error. Algorithm~\ref{alg} carries that error into the gain update.

\section{Proof of the Local Result}\label{app:local}
The proof uses two lemmas. The first linearizes the algorithm, and the second relates stability to the Jacobian.
\begin{lemma}\label{lem:lin}
Let $P\in\cD$ satisfy $P=\T(P)$, and write $P_k=P+X_k$ and $E_k=G_k-\Gamma(P_k)$. Then, as $(X_k,E_k)\to0$,
\begin{equation}\label{eq:linP}
X_{k+1}=(1-\alpha)X_k+\alpha A_P^\top X_kA_P+O(2),
\end{equation}
\begin{equation}\label{eq:linG}
E_{k+1}=(I-2\eta\Lambda H(P))\bigl(E_k+\ell(X_k)\bigr)+O(2),
\end{equation}
where $\ell$ is a linear map and $O(2)$ denotes terms that are at least quadratic in $(X_k,E_k)$.
\end{lemma}
\begin{proof}
\emph{Value step.} By Lemma~\ref{lem:basic}(i), $F(P_k,G_k)=\T(P_k)+E_k^\top H(P_k)E_k$. The last term is $O(2)$. It has \emph{no} linear term in $E_k$, because $\Gamma(P_k)$ is a stationary point of the one-step cost. By Lemma~\ref{lem:basic}(iii) and $\T(P)=P$, $\T(P+X_k)=P+A_P^\top X_kA_P+O(2)$. Insert both into \eqref{eq:Pup} and subtract $P=(1-\alpha)P+\alpha P$. This gives \eqref{eq:linP}.

\emph{Policy step.} By Lemma~\ref{lem:gerr} for the matrix $P_{k+1}$ and by $G_k=E_k+\Gamma(P_k)$,
\begin{equation*}
E_{k+1}=\bigl(I-2\eta\Lambda H(P_{k+1})\bigr)\bigl(E_k+\Gamma(P_k)-\Gamma(P_{k+1})\bigr).
\end{equation*}
Since $\Gamma$ is smooth, $\Gamma(P_k)-\Gamma(P_{k+1})$ equals the derivative of $\Gamma$ at $P$, applied to $X_k-X_{k+1}$, plus $O(2)$. By \eqref{eq:linP}, $X_k-X_{k+1}=\alpha(X_k-A_P^\top X_kA_P)+O(2)$. So $\Gamma(P_k)-\Gamma(P_{k+1})=\ell(X_k)+O(2)$ with a linear map $\ell$. Finally, $H(P_{k+1})=H(P)+\Bb^\top X_{k+1}\Bb$, and $X_{k+1}$ is at least of first order by \eqref{eq:linP}. Replacing $H(P_{k+1})$ by $H(P)$ therefore changes the product only by $O(2)$. This gives \eqref{eq:linG}.
\end{proof}
\begin{lemma}\label{lem:linstab}
Consider an iteration $\xi_{k+1}=f(\xi_k)$ with a fixed point, where $f$ is continuously differentiable near the fixed point. Let $J_0$ be its Jacobian there. The fixed point is locally exponentially stable if and only if $\rho(J_0)<1$.
\end{lemma}
\begin{proof}
Suppose the fixed point is locally exponentially stable. Then there are $C>0$ and $0<\beta<1$ such that, for all small initial errors $\xi_0$ (measured from the fixed point), the error after $k$ steps satisfies $\|\xi_k\|_2\le C\beta^k\|\xi_0\|_2$. By the chain rule, the derivative of the $k$-fold iterate at the fixed point is $J_0^k$, so $\xi_k=J_0^k\xi_0+o(\|\xi_0\|_2)$. Take $\xi_0=sv$ with $\|v\|_2=1$, divide by $s$, and let $s\to0$. This gives $\|J_0^kv\|_2\le C\beta^k$ for every such $v$, hence $\norm{J_0^k}\le C\beta^k$. Since $\rho(J_0)^k=\rho(J_0^k)\le\norm{J_0^k}$, taking $k$th roots and letting $k\to\infty$ gives $\rho(J_0)\le\beta<1$.

Conversely, let $\rho(J_0)<1$. By Fact~\ref{f:4} there is a matrix $Y\succeq I$ with $J_0^\top YJ_0=Y-I$. Measure errors by $\|\xi\|_Y=\sqrt{\xi^\top Y\xi}$. Since $\xi^\top\xi\ge\xi^\top Y\xi/\norm Y$,
\begin{equation*}
\|J_0\xi\|_Y^2=\xi^\top Y\xi-\xi^\top\xi\le\Bigl(1-\frac1{\norm Y}\Bigr)\|\xi\|_Y^2 ,
\end{equation*}
so $J_0$ contracts this norm by a factor $\beta_0<1$. Since $f$ is differentiable, $\xi_{k+1}=J_0\xi_k+o(\|\xi_k\|_Y)$. For any $\beta\in(\beta_0,1)$ there is thus a small ball in this norm on which $\|\xi_{k+1}\|_Y\le\beta\|\xi_k\|_Y$. The iterates stay in the ball, and $\|\xi_k\|_Y\le\beta^k\|\xi_0\|_Y$. This is local exponential stability.
\end{proof}

\restatelocal*
\begin{proof}
\emph{Part (i).} At a fixed point, $P_{k+1}=P_k=P$ and $G_{k+1}=G_k=G$. Then \eqref{eq:Gup} becomes
\begin{equation*}
2\eta\Lambda\bigl(H(P)G-\Bb^\top PA\bigr)=0 .
\end{equation*}
Here $\eta>0$, $\Lambda$ is invertible, and $H(P)$ is invertible by Lemma~\ref{lem:inv}. So this equation is equivalent to $H(P)G=\Bb^\top PA$, that is, to $G=H(P)^{-1}\Bb^\top PA=\Gamma(P)$ by \eqref{eq:Gamma}. Next, \eqref{eq:Pup} becomes $P=(1-\alpha)P+\alpha F(P,G)$, that is, $\alpha(F(P,G)-P)=0$. Since $\alpha>0$, this means $F(P,G)=P$. With $G=\Gamma(P)$, \eqref{eq:FGamma} gives $F(P,\Gamma(P))=\T(P)$, so the condition is $P=\T(P)$. All these steps are equivalences, which proves both directions.

\emph{Part (ii), linearization.} At the fixed point, part (i) gives $P=\T(P)$ and $G=\Gamma(P)$, so Lemma~\ref{lem:lin} applies. It describes the iteration in the variables $(P_k,E_k)$ with $E_k=G_k-\Gamma(P_k)$ instead of $(P_k,G_k)$. The change of variables $(P,G)\mapsto(P,G-\Gamma(P))$ is smooth, and so is its inverse $(P,E)\mapsto(P,E+\Gamma(P))$. By the chain rule, the Jacobian in the new variables is $SJ_0S^{-1}$, where $J_0$ is the Jacobian in the old variables and $S$ is the derivative of the change of variables at the fixed point. So both Jacobians have the same eigenvalues. The terms $O(2)$ do not affect the Jacobian.

\emph{Block structure.} In \eqref{eq:linP} the new value error is independent of $E_k$ to first order. Order the unknowns as $(X,E)$. The linear part of \eqref{eq:linP}--\eqref{eq:linG} then has the form
\begin{equation*}
\begin{bmatrix}X_{k+1}\\E_{k+1}\end{bmatrix}=\begin{bmatrix}\ast&0\\ \ast&\ast\end{bmatrix}\begin{bmatrix}X_k\\E_k\end{bmatrix}.
\end{equation*}
The eigenvalues of a block triangular matrix are those of its diagonal blocks. Here these are the two linear maps
\begin{equation}\label{eq:maps}
\begin{split}
&X\mapsto(1-\alpha)X+\alpha A_P^\top XA_P,\\
&E\mapsto(I-2\eta\Lambda H(P))E .
\end{split}
\end{equation}

\emph{Part (ii), first map in \eqref{eq:maps}.} Suppose first that $A_P^\top$ has a basis of eigenvectors $v_1,\dots,v_n$, with $A_P^\top v_i=\lambda_iv_i$. The matrices $v_iv_j^\top+v_jv_i^\top$ with $i\le j$ form a basis of the (complex) symmetric matrices: they are linearly independent because the $n^2$ products $v_iv_j^\top$ are, and their number $n(n+1)/2$ is the dimension of this space. Since $v_j^\top A_P=(A_P^\top v_j)^\top=\lambda_jv_j^\top$,
\begin{equation*}
A_P^\top(v_iv_j^\top+v_jv_i^\top)A_P=\lambda_i\lambda_j(v_iv_j^\top+v_jv_i^\top).
\end{equation*}
So each basis matrix is an eigenvector of the first map with the eigenvalue $1-\alpha+\alpha\lambda_i\lambda_j$, and these are all eigenvalues. A general $A_P$ is a limit of matrices with a basis of eigenvectors. Since eigenvalues depend continuously on the matrix, the formula also holds for $A_P$.

\emph{Part (ii), second map in \eqref{eq:maps}.} This map multiplies each of the $n$ columns of $E$ by the matrix $I-2\eta\Lambda H(P)$. If $z$ is an eigenvalue of $\Lambda H(P)$, then $1-2\eta z$ is an eigenvalue of this matrix. Hence the eigenvalues of this map are $1-2\eta z$, each counted $n$ times. This proves \eqref{eq:spec}.

It remains to show $\operatorname{Re}[z]>0$. Let $\Lambda H(P)e=ze$ with a complex vector $e\ne0$, and multiply by $e^*W$ from the left. With \eqref{eq:WL} and the blocks \eqref{eq:Hblocks},
\begin{equation*}
\begin{split}
z\,e^*We&=e^*W\Lambda H(P)e\\
&=e_1^*H_{11}e_1+e_1^*H_{12}e_2-e_2^*H_{12}^\top e_1-e_2^*H_{22}e_2 .
\end{split}
\end{equation*}
The numbers $e_1^*H_{12}e_2$ and $e_2^*H_{12}^\top e_1$ are complex conjugates of each other, so their difference is purely imaginary. The other two terms on the right and $e^*We$ are real. Taking real parts, the coupling blocks cancel as in Step 1 of the proof of Lemma~\ref{lem:gda}:
\begin{equation*}
\operatorname{Re}[z]\;e^*We=e_1^*H_{11}e_1+e_2^*(-H_{22})e_2>0 .
\end{equation*}
The right-hand side is positive because $H_{11}\succ0$, $-H_{22}\succ0$ and $e\ne0$. Since $e^*We>0$, we get $\operatorname{Re}[z]>0$.

\emph{Part (iii), stability.} By Lemma~\ref{lem:linstab}, local exponential stability of the fixed point $(\Ps,\Gamma(\Ps))$ holds if and only if all eigenvalues of the Jacobian there have modulus less than one. By \eqref{eq:spec}, the Jacobian has two families of eigenvalues. For the first family, $\rho(\As)<1$ gives $|\lambda_i\lambda_j|<1$, so by the triangle inequality
\begin{equation*}
|1-\alpha+\alpha\lambda_i\lambda_j|\le1-\alpha+\alpha|\lambda_i\lambda_j|<1\quad\text{for all }\alpha\in(0,1].
\end{equation*}
This family never restricts the step sizes. For the second family, expand the squared modulus:
\begin{equation*}
\begin{split}
&|1-2\eta z|^2=1-4\eta\operatorname{Re}[z]+4\eta^2|z|^2<1\\
&\quad\iff4\eta^2|z|^2<4\eta\operatorname{Re}[z]\iff\eta<\frac{\operatorname{Re}[z]}{|z|^2}.
\end{split}
\end{equation*}
This must hold for every eigenvalue $z$ of $\Lambda H(\Ps)$, which is \eqref{eq:etamax}. The condition does not involve $\alpha$.
\end{proof}

\begin{corollary}\label{cor:rate}
Let $\Ps\in\cD$ solve the GARE. The spectral radius of the linearization of Algorithm~\ref{alg} at $(\Ps,\Gamma(\Ps))$ is
\begin{equation*}
\max\Bigl\{1-\alpha+\alpha\rho(\As)^2,\ \max_{z\in\operatorname{spec}(\Lambda H(\Ps))}|1-2\eta z|\Bigr\}.
\end{equation*}
\end{corollary}
\begin{proof}
The eigenvalues are given by \eqref{eq:spec}. By the triangle inequality, $|1-\alpha+\alpha\lambda_i\lambda_j|\le1-\alpha+\alpha\rho(\As)^2$ for all $i,j$. Equality holds if $\lambda_i$ is an eigenvalue of $\As$ of largest modulus and $\lambda_j=\bar\lambda_i$, which is also an eigenvalue because $\As$ is real.
\end{proof}
For fixed $0<\eta<\eta_{\max}$ and sufficiently small $\alpha$, the first term in Corollary~\ref{cor:rate} dominates. The spectral radius gives the worst-case asymptotic factor of the linearization. Individual trajectories may converge faster.

\section{Proof of Convergence With Fast Policies}\label{app:fast}
This appendix proves the facts used in Section~\ref{sec:fast} and then Theorem~\ref{thm:global}, following the overview in Section~\ref{sec:overview}. Appendices~\ref{app:least} and~\ref{app:ceil} show that the least solution and a ceiling exist. Appendix~\ref{app:residual} bounds the distance to $\Ps$ by the residual $P-\T(P)$. Appendix~\ref{app:ineq} gives the basic inequalities for one iteration. Appendix~\ref{app:value} studies value steps with a small error, and Appendix~\ref{app:small} shows that the policy error becomes small. Appendix~\ref{app:proofglobal} combines these results and proves the theorem.

\subsection{Existence of the least solution}\label{app:least}
\begin{proposition}\label{prop:least}
Suppose that the GARE has a positive semidefinite solution in $\cD$. Then the value iteration $X_0=0$, $X_{j+1}=\T(X_j)$ is well defined and converges to a GARE solution $X_\infty\in\cD$ with $0\preceq X_\infty\preceq P$ for every positive semidefinite GARE solution $P\in\cD$. So $X_\infty$ is the least such solution.
\end{proposition}
\begin{proof}
By \eqref{eq:dom}, $0\in\cD$, because $R\succ0$ and $\gamma^2I\succ0$. Let $P\succeq0$ be any GARE solution in $\cD$. We show by induction that
\begin{equation}\label{eq:VIorder}
0\preceq X_j\preceq X_{j+1}\preceq P\qquad\text{for all }j\ge0 .
\end{equation}
All these matrices then lie in $[0,P]$, which is a subset of $\cD$ by Lemma~\ref{lem:basic}(ii), so $\T(X_j)$ is defined.

For $j=0$, the definition \eqref{eq:Gamma} gives $X_1=\T(0)=Q\succeq0=X_0$. Since $0\preceq P$, Lemma~\ref{lem:basic}(ii) gives $X_1=\T(0)\preceq\T(P)=P$. Now suppose $0\preceq X_{j-1}\preceq X_j\preceq P$. Applying Lemma~\ref{lem:basic}(ii) to $X_{j-1}\preceq X_j$ and to $X_j\preceq P$,
\begin{equation*}
X_j=\T(X_{j-1})\preceq\T(X_j)=X_{j+1}\preceq\T(P)=P .
\end{equation*}
This proves \eqref{eq:VIorder}. By Fact~\ref{f:3} the sequence $X_j$ converges to a limit $X_\infty$. The interval $[0,P]$ is closed by Fact~\ref{f:6}, so $X_\infty\in[0,P]\subset\cD$. Letting $j\to\infty$ in $X_{j+1}=\T(X_j)$ and using continuity of $\T$ gives $X_\infty=\T(X_\infty)$. The sequence $X_j$ does not depend on $P$. Hence its limit satisfies $X_\infty\preceq P$ for \emph{every} positive semidefinite GARE solution $P$ in $\cD$, so $X_\infty$ is the least one.
\end{proof}

\subsection{Existence of a ceiling}\label{app:ceil}
\begin{lemma}\label{lem:ceil}
Under Assumption~\ref{as}, let $X=\sum_{j\ge0}(\As^\top)^j\As^j$. Then $\Ps+\varepsilon X$ is a ceiling for all sufficiently small $\varepsilon>0$.
\end{lemma}
\begin{proof}
By Assumption~\ref{as}, $\rho(\As)<1$. So Fact~\ref{f:4} with $Z=\As$ shows that $X$ exists, $X\succeq I$ and $\As^\top X\As=X-I$. Let $\bar P=\Ps+\varepsilon X$. Then $\bar P\succeq\Ps$, and $\bar P$ lies in the open set $\cD$ for small $\varepsilon$. We check the two conditions in Definition~\ref{def:ceil}.

\emph{First condition: $\T(\bar P)\prec\bar P$.} By Lemma~\ref{lem:basic}(iii) with $P_1=\bar P$, $P_2=\Ps$, and by $\T(\Ps)=\Ps$,
\begin{equation*}
\T(\bar P)=\T(\Ps)+A_{\bar P}^\top(\bar P-\Ps)\As=\Ps+\varepsilon A_{\bar P}^\top X\As .
\end{equation*}
In particular $A_{\bar P}^\top X\As=(\T(\bar P)-\Ps)/\varepsilon$ is symmetric. As $\varepsilon\to0$, $\bar P\to\Ps$ and hence $A_{\bar P}^\top X\As\to\As^\top X\As=X-I$. So for small $\varepsilon$ the difference between $A_{\bar P}^\top X\As$ and $X-I$ has norm at most $\frac12$, and Fact~\ref{f:2} gives $A_{\bar P}^\top X\As\preceq X-I+\frac12I=X-\frac12I$. Therefore
\begin{equation*}
\T(\bar P)\preceq\Ps+\varepsilon\bigl(X-\tfrac12I\bigr)=\bar P-\tfrac\varepsilon2I\prec\bar P .
\end{equation*}

\emph{Second condition: uniqueness in $[\Ps,\bar P]$.} Let $P\in[\Ps,\bar P]$. Then $0\preceq P-\Ps\preceq\varepsilon X\preceq\varepsilon\norm XI$, so $\norm{P-\Ps}\le\varepsilon\norm X$ by Fact~\ref{f:2}. The matrix $A_P$ and its spectral radius depend continuously on $P$, and $\rho(\As)<1$. Hence, for small $\varepsilon$, $\rho(A_P)<1$ for all $P$ in this interval. By Proposition~\ref{prop:second}, every GARE solution $P\ne\Ps$ in $\cD$ satisfies $\rho(A_P)>1$. So $\Ps$ is the only GARE solution in the interval. The proof of Proposition~\ref{prop:second} in Appendix~\ref{sec:second} does not use any result of the present appendix.
\end{proof}

\subsection{The distance to the solution}\label{app:residual}
From now on, let $\bar P$ be a ceiling. By \eqref{eq:Gamma}, $\T(0)=Q$, and $Q\succ0$ by Assumption~\ref{as}. By Definition~\ref{def:ceil}, $\T(\bar P)\prec\bar P$. The set $\cD$ is open and contains $0$ and $\bar P$, and $\T$ is continuous on $\cD$ by Lemma~\ref{lem:inv}. So we can fix numbers $\tau>0$ and $\delta_0>0$ so small that $-\tau I$ and $\bar P+\tau I$ lie in $\cD$ and
\begin{equation}\label{eq:ends}
\begin{split}
&\T(-\tau I)-\delta_0I\succeq-\tau I,\qquad\ \,\T(-\tau I)\succeq0,\\
&\T(\bar P+\tau I)+\delta_0I\preceq\bar P+\tau I,\qquad\T(\bar P+\tau I)\preceq\bar P .
\end{split}
\end{equation}
We will show that all iterates $P_k$ stay in the interval
\begin{equation}\label{eq:I}
\mathcal I=[-\tau I,\ \bar P+\tau I].
\end{equation}
It is a compact convex subset of $\cD$ by Fact~\ref{f:6} and Lemma~\ref{lem:basic}(ii), and it contains $\Ps$, because $0\preceq\Ps\preceq\bar P$. By Lemma~\ref{lem:inv} and Fact~\ref{f:6}, the functions $\T$, $\Gamma$ and $H$ are bounded and Lipschitz on $\mathcal I$.

In the rest of this appendix, $C\ge1$ denotes a constant that does not depend on $\alpha$, $\eta$, $k$ or the individual initial condition. It may increase from line to line.
\begin{lemma}\label{lem:residual}
There is a constant $C$ with $\norm{P-\Ps}\le C\norm{P-\T(P)}$ for all $P\in\mathcal I$.
\end{lemma}
\begin{proof}
\emph{Step 1: $\Ps$ is the only GARE solution in $\mathcal I$.} Let $X_0=-\tau I$ and $X_{j+1}=\T(X_j)$. By \eqref{eq:ends}, $X_0\preceq X_1$ and $X_1\succeq0$, and we have $X_0\preceq\Ps$. Applying the monotone operator $\T$ repeatedly gives $X_j\preceq X_{j+1}$ and $X_j\preceq\T(\Ps)=\Ps$ for all $j$. By Fact~\ref{f:3} the sequence converges, and by continuity of $\T$ its limit is a GARE solution in $[0,\Ps]$. Since $\Ps$ is the least positive semidefinite solution, the limit is $\Ps$.

Now let $Y_0=\bar P+\tau I$ and $Y_{j+1}=\T(Y_j)$. By \eqref{eq:ends}, $Y_1\preceq\bar P\preceq Y_0$, and we have $Y_0\succeq\Ps$. In the same way, the sequence $Y_j$ decreases and converges to a GARE solution in $[\Ps,\bar P]$. By Definition~\ref{def:ceil}, this solution is $\Ps$.

Finally, let $P\in\mathcal I$ with $P=\T(P)$. Then $X_0\preceq P\preceq Y_0$. Applying $\T$ to these inequalities $j$ times leaves $P$ unchanged, so $X_j\preceq P\preceq Y_j$ for all $j$. Letting $j\to\infty$ gives $P=\Ps$.

\emph{Step 2: near $\Ps$.} By Lemma~\ref{lem:basic}(iii) with $P_1=\Ps$ and $P_2=P$, and by $\T(\Ps)=\Ps$, we have $\T(P)-\Ps=\As^\top(P-\Ps)A_P$. Therefore
\begin{equation}\label{eq:resid}
P-\T(P)=(P-\Ps)-\As^\top(P-\Ps)A_P .
\end{equation}
For fixed $P$, the right-hand side is the linear map $Z\mapsto Z-\As^\top ZA_P$ on $n\times n$ matrices, applied to $Z=P-\Ps$. For $P=\Ps$ this map is invertible. Indeed, if $Z=\As^\top Z\As$, then $Z=(\As^\top)^jZ\As^j$ for all $j$, and the right-hand side tends to $0$ by Fact~\ref{f:4}, so $Z=0$. The map depends continuously on $P$. So there is a ball around $\Ps$ such that the map is invertible for all $P\in\mathcal I$ in this ball and the norms of the inverses are at most $C$. For these $P$, \eqref{eq:resid} gives $\norm{P-\Ps}\le C\norm{P-\T(P)}$.

\emph{Step 3: away from $\Ps$.} The set of all $P\in\mathcal I$ outside the open ball is compact. By Step 1, the continuous function $\norm{P-\T(P)}$ is positive on this set, so by Fact~\ref{f:6} it has a positive minimum there. Since $\norm{P-\Ps}$ is bounded on $\mathcal I$, the claimed inequality also holds on this set if $C$ is large enough.
\end{proof}

\subsection{Two basic inequalities}\label{app:ineq}
Let $\bar\eta$ and $c$ be the constants of Lemma~\ref{lem:gda} for the compact set $\mathcal I$, and let $\eta\le\bar\eta$. Let
\begin{equation}\label{eq:Ek}
E_k=G_k-\Gamma(P_k)
\end{equation}
be the policy error, defined whenever $P_k\in\cD$. We measure it in the norm $\|\cdot\|_W$ introduced before Lemma~\ref{lem:gda}.

\begin{lemma}\label{lem:ineq}
There is a constant $C$ such that the following holds for all $0<\alpha\le1$ and $0<\eta\le\bar\eta$.
\begin{enumerate}
\item[(i)] If $P_k\in\mathcal I$, then
\begin{equation}\label{eq:pert}
P_{k+1}=(1-\alpha)P_k+\alpha\T(P_k)+\alpha E_k^\top H(P_k)E_k ,
\end{equation}
\begin{equation}\label{eq:Delta}
\norm{E_k^\top H(P_k)E_k}\le C\|E_k\|_W^2 ,
\end{equation}
\begin{equation}\label{eq:move}
\norm{P_{k+1}-P_k}\le\alpha C\bigl(\norm{P_k-\Ps}+\|E_k\|_W^2\bigr).
\end{equation}
\item[(ii)] If $P_k\in\mathcal I$ and $P_{k+1}\in\mathcal I$, then
\begin{equation}\label{eq:track}
\|E_{k+1}\|_W\le(1-c\eta)\|E_k\|_W+\alpha C\bigl(\norm{P_k-\Ps}+\|E_k\|_W^2\bigr).
\end{equation}
\end{enumerate}
\end{lemma}
\begin{proof}
\emph{Part (i).} By Lemma~\ref{lem:basic}(i) and \eqref{eq:Ek}, $F(P_k,G_k)=\T(P_k)+E_k^\top H(P_k)E_k$. So \eqref{eq:Pup} becomes \eqref{eq:pert}.

The function $H$ is bounded on $\mathcal I$. Moreover, $\norm{E}=\norm{W^{-1/2}W^{1/2}E}\le\norm{W^{-1/2}}\|E\|_W$ for every $E$. We therefore have
\begin{equation*}
\norm{E_k^\top H(P_k)E_k}\le\norm{E_k}^2\norm{H(P_k)}\le C\|E_k\|_W^2,
\end{equation*}
which is \eqref{eq:Delta}.

Since $\T$ is Lipschitz on $\mathcal I$ and $\T(\Ps)=\Ps$, the triangle inequality gives
\begin{equation*}
\norm{\T(P_k)-P_k}\le\norm{\T(P_k)-\T(\Ps)}+\norm{\Ps-P_k}\le C\norm{P_k-\Ps}.
\end{equation*}
Subtracting $P_k$ from \eqref{eq:pert} gives $P_{k+1}-P_k=\alpha(\T(P_k)-P_k)+\alpha E_k^\top H(P_k)E_k$. The triangle inequality, the last bound and \eqref{eq:Delta} imply \eqref{eq:move}.

\emph{Part (ii).} The policy step contracts the error relative to $\Gamma(P_{k+1})$. By Lemma~\ref{lem:gerr} with $P=P_{k+1}$ and by $G_k=E_k+\Gamma(P_k)$,
\begin{align*}
E_{k+1}&=G_{k+1}-\Gamma(P_{k+1})\\
&=\bigl(I-2\eta\Lambda H(P_{k+1})\bigr)\bigl(G_k-\Gamma(P_{k+1})\bigr)\\
&=\bigl(I-2\eta\Lambda H(P_{k+1})\bigr)\bigl(E_k+\Gamma(P_k)-\Gamma(P_{k+1})\bigr).
\end{align*}
By Lemma~\ref{lem:gda} with $1-c\eta\le1$ and the triangle inequality,
\begin{equation*}
\|E_{k+1}\|_W\le(1-c\eta)\|E_k\|_W+\|\Gamma(P_k)-\Gamma(P_{k+1})\|_W .
\end{equation*}
Since $\Gamma$ is Lipschitz on $\mathcal I$, the last term is at most $C\norm{P_{k+1}-P_k}$. With \eqref{eq:move} this gives \eqref{eq:track}.
\end{proof}
In words: one iteration moves the target gain $\Gamma(P_k)$ by an amount of order $\alpha$, while the policy step reduces the error by the factor $1-c\eta$.

\subsection{Value steps with a small error}\label{app:value}
By \eqref{eq:pert}, the value step is a damped step of value iteration plus the error $\alpha E_k^\top H(P_k)E_k$. The next lemma treats this error as an arbitrary small perturbation. The idea is to compare $P_k$ with a monotone sequence. A monotone sequence in a bounded interval can move only a bounded total distance. So one of its first $j$ steps is short, and at this step the distance to $\Ps$ is small by Lemma~\ref{lem:residual}.
\begin{lemma}\label{lem:mono}
Let $0\le\delta\le\delta_0$ and $0<\alpha\le1$.
\begin{enumerate}
\item[(i)] If $P_k\in\mathcal I$ and $\norm{E_k^\top H(P_k)E_k}\le\delta$, then $P_{k+1}\in\mathcal I$.
\item[(ii)] There is a constant $C$, which also does not depend on $\delta$, with the following property. If the assumptions of (i) hold for all $k\ge N$, then
\begin{equation}\label{eq:reach}
\norm{P_{N+j}-\Ps}\le C\Bigl(\delta+\frac1{\alpha j}\Bigr)\qquad\text{for all }j\ge1 .
\end{equation}
\end{enumerate}
\end{lemma}
\begin{proof}
\emph{Part (i).} By Fact~\ref{f:2}, $E_k^\top H(P_k)E_k\succeq-\delta I$. Since $P_k\succeq-\tau I$ and $\T$ is monotone, \eqref{eq:pert}, $\delta\le\delta_0$ and \eqref{eq:ends} give
\begin{equation*}
P_{k+1}\succeq(1-\alpha)(-\tau I)+\alpha\bigl(\T(-\tau I)-\delta I\bigr)\succeq(1-\alpha)(-\tau I)+\alpha(-\tau I)=-\tau I .
\end{equation*}
In the same way, $E_k^\top H(P_k)E_k\preceq\delta I$ and $P_k\preceq\bar P+\tau I$ give
\begin{equation*}
P_{k+1}\preceq(1-\alpha)(\bar P+\tau I)+\alpha\bigl(\T(\bar P+\tau I)+\delta I\bigr)\preceq\bar P+\tau I .
\end{equation*}

\emph{Part (ii), a monotone sequence below the iterates.} Let $X_0=-\tau I$ and
\begin{equation*}
X_{j+1}=(1-\alpha)X_j+\alpha\bigl(\T(X_j)-\delta I\bigr).
\end{equation*}
The map from $X_j$ to $X_{j+1}$ preserves the order $\preceq$, because $\T$ does and $1-\alpha\ge0$. By \eqref{eq:ends}, $X_1\succeq X_0$. Applying the map repeatedly gives $X_{j+1}\succeq X_j$ for all $j$. We also have $X_j\preceq P_{N+j}$ for all $j$. For $j=0$ this holds because $P_N\in\mathcal I$. If it holds for $j$, then \eqref{eq:pert} gives
\begin{equation*}
X_{j+1}\preceq(1-\alpha)P_{N+j}+\alpha\bigl(\T(P_{N+j})-\delta I\bigr)\preceq P_{N+j+1} .
\end{equation*}
In particular, $-\tau I\preceq X_j\preceq\bar P+\tau I$, so all $X_j$ lie in $\mathcal I$, and all steps above are defined.

\emph{Part (ii), a short step.} Let $\Delta_i=\T(X_i)-\delta I-X_i$. Then $X_{i+1}-X_i=\alpha\Delta_i$, so $\Delta_i\succeq0$. Summing over $i=0,\dots,j-1$ gives
\begin{equation*}
\alpha\sum_{i=0}^{j-1}\Delta_i=X_j-X_0\preceq(\bar P+\tau I)+\tau I .
\end{equation*}
Take traces. The sum of the $j$ nonnegative numbers $\tr(\Delta_i)$ is at most $C/\alpha$, so at least one of them is at most $C/(\alpha j)$. For this $i$, all eigenvalues of $\Delta_i$ are nonnegative and their sum is $\tr(\Delta_i)$, so $\norm{\Delta_i}\le\tr(\Delta_i)\le C/(\alpha j)$. Since $\T(X_i)-X_i=\Delta_i+\delta I$, we get $\norm{X_i-\T(X_i)}\le\delta+C/(\alpha j)$, and Lemma~\ref{lem:residual} gives $\norm{X_i-\Ps}\le C\bigl(\delta+\frac1{\alpha j}\bigr)$. Since $i<j$ and the sequence is increasing,
\begin{equation*}
P_{N+j}\succeq X_j\succeq X_i\succeq\Ps-C\Bigl(\delta+\frac1{\alpha j}\Bigr)I .
\end{equation*}

\emph{Part (ii), the upper bound.} Let $X_0=\bar P+\tau I$ and $X_{j+1}=(1-\alpha)X_j+\alpha(\T(X_j)+\delta I)$. The same argument with all inequalities reversed shows that this sequence decreases, that $X_j\succeq P_{N+j}$, and that $P_{N+j}\preceq\Ps+C\bigl(\delta+\frac1{\alpha j}\bigr)I$. Both bounds and Fact~\ref{f:2} give \eqref{eq:reach}.
\end{proof}

\subsection{The policy error becomes small}\label{app:small}
At the start, $P_0\in[0,\bar P]$ and $G_0$ is bounded. Since $\Gamma$ is bounded on $[0,\bar P]$, there is a number $m\ge1$ with $\|E_0\|_W\le m$ for all allowed initial conditions.
\begin{lemma}\label{lem:small}
Let $\varepsilon\in(0,1]$. There are $\kappa>0$ and $C$, which may depend on $\varepsilon$, with the following property. If $0<\eta\le\bar\eta$, $0<\alpha\le1$ and $\alpha\le\kappa\eta$, then there is an integer $N\le C/\eta$ such that
\begin{equation}\label{eq:small}
P_k\in\mathcal I,\quad\|E_k\|_W\le m\quad\text{for all }k\ge0,\qquad\text{and}\qquad\|E_k\|_W\le\varepsilon\quad\text{for all }k\ge N .
\end{equation}
\end{lemma}
\begin{proof}
It suffices to prove the lemma for small $\varepsilon$. So we may assume that $C\varepsilon^2\le\delta_0$ with the constant $C$ of \eqref{eq:Delta}.

\emph{Step 1: a simpler inequality.} If $P_k,P_{k+1}\in\mathcal I$ and $\|E_k\|_W\le m$, then the term in parentheses in \eqref{eq:track} is bounded. With $\alpha\le\kappa\eta$, \eqref{eq:track} gives $\|E_{k+1}\|_W\le(1-c\eta)\|E_k\|_W+C\kappa\eta$. Let $\kappa$ be so small that $C\kappa\le\frac12c\varepsilon$ with this $C$. Then
\begin{equation}\label{eq:simple}
\|E_{k+1}\|_W\le(1-c\eta)\|E_k\|_W+\tfrac12c\eta\varepsilon .
\end{equation}
Consequently, $\|E_k\|_W\le m$ implies $\|E_{k+1}\|_W\le m$, because $\varepsilon\le1\le m$. In the same way, $\|E_k\|_W\le\varepsilon$ implies $\|E_{k+1}\|_W\le\varepsilon$.

\emph{Step 2: the first $N$ iterations.} Let $N$ be the smallest integer with $e^{-c\eta N}m\le\frac12\varepsilon$. Then $N\le1+\ln(2m/\varepsilon)/(c\eta)\le C/\eta$, because $\eta\le\bar\eta$. We show by induction that $P_k\in\mathcal I$ and $\|E_k\|_W\le m$ for $0\le k\le N$. This holds for $k=0$. Suppose it holds for all indices up to some $k<N$. By \eqref{eq:move}, each of the steps up to $P_{k+1}$ changes the value matrix by at most $\alpha C$. So
\begin{equation*}
\norm{P_{k+1}-P_0}\le(k+1)\alpha C\le N\alpha C\le\frac{C\alpha}\eta\le C\kappa .
\end{equation*}
If $\kappa$ is so small that $C\kappa\le\tau$, then $P_0\in[0,\bar P]$ and Fact~\ref{f:2} give $P_{k+1}\in\mathcal I$. Now \eqref{eq:simple} applies and gives $\|E_{k+1}\|_W\le m$.

Applying \eqref{eq:simple} $N$ times and bounding the geometric series by $\sum_{j\ge0}(1-c\eta)^j=1/(c\eta)$,
\begin{equation*}
\|E_N\|_W\le(1-c\eta)^Nm+\frac{c\eta\varepsilon}{2c\eta}\le e^{-c\eta N}m+\tfrac12\varepsilon\le\varepsilon .
\end{equation*}

\emph{Step 3: the later iterations.} Let $k\ge N$ with $P_k\in\mathcal I$ and $\|E_k\|_W\le\varepsilon$. By \eqref{eq:Delta} and the choice of $\varepsilon$, $\norm{E_k^\top H(P_k)E_k}\le C\varepsilon^2\le\delta_0$. So $P_{k+1}\in\mathcal I$ by Lemma~\ref{lem:mono}(i), and $\|E_{k+1}\|_W\le\varepsilon$ by Step 1. By induction, this holds for all $k\ge N$. Since $\varepsilon\le m$, \eqref{eq:small} follows.
\end{proof}

\subsection{Proof of the theorem}\label{app:proofglobal}
\restateglobal*
\begin{proof}
\emph{Step 1: contraction near $\Ps$.} Let $X\succeq I$ be the matrix from Lemma~\ref{lem:ceil}. It satisfies $\As^\top X\As=X-I$. Let
\begin{equation}\label{eq:omega0}
\omega=\frac1{4\norm X}\le\frac14,\qquad\|Z\|_X=\norm{X^{-1/2}ZX^{-1/2}}\quad\text{for }Z\in\Sn .
\end{equation}
Since $X\preceq\norm XI$, we have $I\succeq X/\norm X=4\omega X$, and therefore $\As^\top X\As\preceq(1-4\omega)X$. Multiplying by $X^{-1/2}$ from both sides gives
\begin{equation*}
\bigl(X^{1/2}\As X^{-1/2}\bigr)^\top\bigl(X^{1/2}\As X^{-1/2}\bigr)\preceq(1-4\omega)I,\qquad\text{that is,}\qquad\norm{X^{1/2}\As X^{-1/2}}^2\le1-4\omega .
\end{equation*}
Since $A_P$ depends continuously on $P$, there is $r>0$ such that $\norm{X^{1/2}A_PX^{-1/2}}^2\le1-2\omega$ for all $P\in\mathcal I$ with $\norm{P-\Ps}\le r$. For these $P$, Lemma~\ref{lem:basic}(iii) gives $\T(P)-\Ps=\As^\top(P-\Ps)A_P$, and hence
\begin{equation*}
X^{-1/2}(\T(P)-\Ps)X^{-1/2}=\bigl(X^{1/2}\As X^{-1/2}\bigr)^\top\,X^{-1/2}(P-\Ps)X^{-1/2}\,\bigl(X^{1/2}A_PX^{-1/2}\bigr).
\end{equation*}
The first and the last factor both have norm at most $\sqrt{1-2\omega}$. Therefore
\begin{equation}\label{eq:contr}
\|\T(P)-\Ps\|_X\le(1-2\omega)\|P-\Ps\|_X\qquad\text{if }P\in\mathcal I,\ \norm{P-\Ps}\le r .
\end{equation}

\emph{Step 2: the iterates reach this neighborhood.} Let $\varepsilon\in(0,1]$, and suppose that $\eta\le\bar\eta$ and $\alpha\le\kappa\eta$ with the $\kappa$ from Lemma~\ref{lem:small}. By \eqref{eq:small} and \eqref{eq:Delta}, $\norm{E_k^\top H(P_k)E_k}\le C\varepsilon^2$ for all $k\ge N$. If $\varepsilon$ is small, then $C\varepsilon^2\le\delta_0$, and Lemma~\ref{lem:mono}(ii) with $\delta=C\varepsilon^2$ gives
\begin{equation*}
\norm{P_{N+j}-\Ps}\le C\Bigl(\varepsilon^2+\frac1{\alpha j}\Bigr)\qquad(j\ge1).
\end{equation*}
This $C$ does not depend on $\varepsilon$. We now fix $\varepsilon$ so small that $C\varepsilon^2\le\frac r2$. For $j\ge2C/(\alpha r)$ the right-hand side is then at most $r$. By Lemma~\ref{lem:small} and $\alpha\le\kappa\eta$, $N\le C/\eta\le C\kappa/\alpha$. So there is an integer $N_1\le C/\alpha$ with
\begin{equation}\label{eq:near}
\norm{P_k-\Ps}\le r\quad\text{and}\quad\|E_k\|_W\le1\qquad\text{for all }k\ge N_1 .
\end{equation}

\emph{Step 3: two inequalities near $\Ps$.} Let $k\ge N_1$. Then $\|E_k\|_W^2\le\|E_k\|_W$ by \eqref{eq:near}. All norms on $\Sn$ are equivalent, so $\|\cdot\|_X$ and $\norm\cdot$ differ at most by constant factors. Subtract $\Ps$ from \eqref{eq:pert} and use \eqref{eq:contr} and \eqref{eq:Delta}. Together with \eqref{eq:track} this shows that there is a constant $C$ with
\begin{align}
\|P_{k+1}-\Ps\|_X&\le(1-2\omega\alpha)\|P_k-\Ps\|_X+\alpha C\|E_k\|_W ,\label{eq:arec}\\
\|E_{k+1}\|_W&\le(1-c\eta)\|E_k\|_W+\alpha C\bigl(\|P_k-\Ps\|_X+\|E_k\|_W\bigr).\label{eq:erec}
\end{align}
For \eqref{eq:arec} we used $(1-\alpha)+\alpha(1-2\omega)=1-2\omega\alpha$. In the rest of this step and in Step 4, $C$ is this fixed constant. It does not change if $\kappa$ is made smaller.

\emph{Step 4: a weighted sum decreases.} Multiply \eqref{eq:erec} by $\omega/C$ and add it to \eqref{eq:arec}. On the right-hand side, the factor of $\|P_k-\Ps\|_X$ is $1-2\omega\alpha+\omega\alpha=1-\omega\alpha$, and the factor of $\|E_k\|_W$ is
\begin{equation*}
\frac\omega C(1-c\eta)+\alpha C+\alpha\omega .
\end{equation*}
Let $\kappa$ also be so small that
\begin{equation}\label{eq:kappa}
\kappa(C+\omega)\le\frac{\omega c}{2C}\qquad\text{and}\qquad\kappa\omega\le\frac c2 .
\end{equation}
With $\alpha\le\kappa\eta$, the first condition gives $\alpha(C+\omega)\le\frac\omega C\cdot\frac{c\eta}2$, and the second one gives $\omega\alpha\le\frac{c\eta}2$. Therefore
\begin{equation*}
\frac\omega C(1-c\eta)+\alpha(C+\omega)\le\frac\omega C\Bigl(1-\frac{c\eta}2\Bigr)\le\frac\omega C(1-\omega\alpha).
\end{equation*}
Hence, for all $k\ge N_1$,
\begin{equation}\label{eq:wsum}
\|P_{k+1}-\Ps\|_X+\frac\omega C\|E_{k+1}\|_W\le(1-\omega\alpha)\Bigl(\|P_k-\Ps\|_X+\frac\omega C\|E_k\|_W\Bigr).
\end{equation}

\emph{Step 5: all $k$.} From now on $C$ may again increase from line to line. By \eqref{eq:small}, $P_k\in\mathcal I$ and $\|E_k\|_W\le m$ for all $k$, so $\norm{P_k-\Ps}+\|E_k\|_W\le C$ for all $k$. For $k\ge N_1$, applying \eqref{eq:wsum} $k-N_1$ times and using again that the norms are equivalent,
\begin{equation*}
\norm{P_k-\Ps}+\|E_k\|_W\le C(1-\omega\alpha)^{k-N_1}=C(1-\omega\alpha)^{-N_1}(1-\omega\alpha)^k .
\end{equation*}
Since $\omega\alpha\le\frac14$ and $-\ln(1-x)\le2x$ for $0\le x\le\frac12$, $(1-\omega\alpha)^{-N_1}\le e^{2\omega\alpha N_1}\le C$ by $N_1\le C/\alpha$. For $k<N_1$ we have $(1-\omega\alpha)^k\ge(1-\omega\alpha)^{N_1}\ge1/C$. So in both cases
\begin{equation}\label{eq:allk}
\norm{P_k-\Ps}+\|E_k\|_W\le C(1-\omega\alpha)^k\qquad\text{for all }k\ge0 .
\end{equation}

\emph{Step 6: return to the gains.} By \eqref{eq:Ek}, $G_k-\Gamma(\Ps)=E_k+\Gamma(P_k)-\Gamma(\Ps)$. Since $\Gamma$ is Lipschitz on $\mathcal I$ and $\norm{E_k}\le\norm{W^{-1/2}}\|E_k\|_W$, \eqref{eq:allk} gives
\begin{equation*}
\norm{G_k-\Gamma(\Ps)}\le C\bigl(\|E_k\|_W+\norm{P_k-\Ps}\bigr)\le C(1-\omega\alpha)^k .
\end{equation*}
The blocks of $G_k-\Gamma(\Ps)$ are $K_k-K^\star$ and $-(L_k-L^\star)$, and the norm of a block is at most the norm of the whole matrix. Adding the bounds for $P_k$, $K_k$ and $L_k$ proves \eqref{eq:main}. All iterates $P_k$ lie in $\mathcal I\subset\cD$ by \eqref{eq:small}.
\end{proof}

\begin{remark}\label{rem:rate}
The proof gives the explicit rate constant $\omega=1/(4\norm X)$ with $X$ from Lemma~\ref{lem:ceil}. Near the solution, Corollary~\ref{cor:rate} gives the exact rate of the linearization. For $\alpha=\kappa\eta\le1$ and $0<\delta<C$, \eqref{eq:main} guarantees error at most $\delta$ after $\lceil\log(C/\delta)/(\omega\kappa\eta)\rceil$ iterations, an $O(1/\eta)$ upper bound at fixed accuracy. The ratio $\kappa$ is only shown to exist, because the constant in Lemma~\ref{lem:residual} comes from a compactness argument.
\end{remark}

\section{Proofs for Section~\ref{sec:necessary}}\label{app:necessary}
\subsection{Scalar formulas}\label{sec:scalar}
Let $x_t$, $u_t$ and $w_t$ be scalars and write $a,b,d,q,r$ for the data and $p$ for $P$. Let
\begin{equation}\label{eq:theta}
\vartheta=\frac{b^2}r-\frac{d^2}{\gamma^2}.
\end{equation}
\begin{lemma}\label{lem:scalar}
Let $p\in\cD$. Then $1+\vartheta p>0$,
\begin{equation}\label{eq:Tscalar}
A_p=\frac a{1+\vartheta p},\qquad\T(p)=q+a\,p\,A_p=q+\frac{a^2p}{1+\vartheta p},
\end{equation}
and
\begin{equation}\label{eq:Tminus}
\T(p)-p=-\frac{\vartheta p^2+(1-a^2-q\vartheta)p-q}{1+\vartheta p}.
\end{equation}
In particular, $p$ solves the GARE if and only if
\begin{equation}\label{eq:quad}
\vartheta p^2+(1-a^2-q\vartheta)p-q=0 .
\end{equation}
\end{lemma}
\begin{proof}
Write $K$ and $-L$ for the two entries of $\Gamma(p)$. The two rows of \eqref{eq:stat} are $rK=bpA_p$ and $\gamma^2L=dpA_p$, that is, $K=\frac brpA_p$ and $L=\frac d{\gamma^2}pA_p$. Hence
\begin{equation*}
\begin{split}
A_p&=a-bK+dL=a-\Bigl(\frac{b^2}r-\frac{d^2}{\gamma^2}\Bigr)pA_p\\
&=a-\vartheta pA_p\quad\Longrightarrow\quad A_p=\frac a{1+\vartheta p},
\end{split}
\end{equation*}
and \eqref{eq:TAPA} gives the second part of \eqref{eq:Tscalar}.
The division is allowed, because $1+\vartheta p>0$ for $p\in\cD$. To see this, compute the determinant of $H(p)$, whose entries are $H_{11}=r+b^2p$, $H_{12}=bdp$ and $H_{22}=d^2p-\gamma^2$:
\begin{align*}
\det H(p)&=(r+b^2p)(d^2p-\gamma^2)-b^2d^2p^2\\
&=rd^2p-r\gamma^2-b^2\gamma^2p\\
&=-r\gamma^2\Bigl(1+\frac{b^2}rp-\frac{d^2}{\gamma^2}p\Bigr)=-r\gamma^2(1+\vartheta p).
\end{align*}
By \eqref{eq:Hblocks}, $H_{11}>0$ and $H_{22}<0$, so $\det H=H_{11}H_{22}-H_{12}^2<0$. Since $r\gamma^2>0$, this means $1+\vartheta p>0$.

Inserting \eqref{eq:Tscalar} into $\T(p)-p$ gives
\begin{equation*}
\begin{split}
\T(p)-p&=\frac{q(1+\vartheta p)+a^2p-p(1+\vartheta p)}{1+\vartheta p}\\
&=-\frac{\vartheta p^2+(1-a^2-q\vartheta)p-q}{1+\vartheta p}.
\end{split}
\end{equation*}
This is \eqref{eq:Tminus}. Since the denominator is positive, $\T(p)=p$ holds if and only if the numerator is zero, which is \eqref{eq:quad}. This equation is quadratic for $\vartheta\ne0$ and reduces to $(1-a^2)p=q$ for $\vartheta=0$.
\end{proof}

\subsection{A second equilibrium}\label{sec:second}
\restatesecond*
\begin{proof}
\emph{Fixed point.} By assumption $P'\in\cD$ and $P'=\T(P')$. Theorem~\ref{thm:local}(i) says that $(P',\Gamma(P'))$ is a fixed point for all step sizes.

\emph{Spectral radius.} Let $P'\ne\Ps$. Since $P'=\T(P')$ and $\Ps=\T(\Ps)$, Lemma~\ref{lem:basic}(iii) with $P_1=P'$ and $P_2=\Ps$ gives
\begin{equation*}
P'-\Ps=\T(P')-\T(\Ps)=A_{P'}^\top(P'-\Ps)\As .
\end{equation*}
Substituting this equation into itself gives $P'-\Ps=(A_{P'}^\top)^j(P'-\Ps)\As^j$ for every integer $j\ge1$. The spectral norm is submultiplicative and does not change under transposition, so
\begin{equation*}
\norm{P'-\Ps}\le \norm{A_{P'}^j}\,\norm{P'-\Ps}\,\norm{\As^j}.
\end{equation*}
Divide by $\norm{P'-\Ps}>0$ and take $j$th roots:
\begin{equation*}
1\le\norm{A_{P'}^j}^{1/j}\,\norm{\As^j}^{1/j} .
\end{equation*}
Since $\lim_{j\to\infty}\norm{M^j}^{1/j}=\rho(M)$ for every square matrix $M$, letting $j\to\infty$ gives $1\le\rho(A_{P'})\rho(\As)$. In particular $\rho(\As)>0$, and since $\rho(\As)<1$, we obtain $\rho(A_{P'})\ge1/\rho(\As)>1$.

\emph{Instability.} Let $\lambda_i$ be an eigenvalue of $A_{P'}$ with $|\lambda_i|=\rho(A_{P'})>1$. The matrix is real, so $\bar\lambda_i$ is also an eigenvalue (if $\lambda_i$ is real, it is $\lambda_i$ itself). By \eqref{eq:spec} the Jacobian at $(P',\Gamma(P'))$ then has the eigenvalue
\begin{equation*}
1-\alpha+\alpha\lambda_i\bar\lambda_i=1-\alpha+\alpha|\lambda_i|^2=1+\alpha\bigl(\rho(A_{P'})^2-1\bigr)>1 .
\end{equation*}
A fixed point of a smooth iteration is unstable if its Jacobian has an eigenvalue of modulus greater than one. This is the linearization criterion.

\emph{Existence.} Take $(a,b,d,q,r,\gamma)=(0.5,0.1,1,0.1,1,1)$. By \eqref{eq:theta}, $\vartheta=0.01-1=-0.99$. The coefficient of $p$ in \eqref{eq:quad} is $1-0.25+0.099=0.849$, so \eqref{eq:quad} becomes
\begin{equation*}
\begin{split}
&-0.99p^2+0.849p-0.1=0,\\
&p=\tfrac{0.849\pm\sqrt{0.849^2-4\cdot0.99\cdot0.1}}{1.98}=\tfrac{0.849\pm\sqrt{0.324801}}{1.98}.
\end{split}
\end{equation*}
The two roots are $\Ps\approx0.1410$ and $P'\approx0.7166$. Both satisfy the conditions for $\cD$ in \eqref{eq:dom}, since $\gamma^2-d^2p=1-p>0$ and $r+b^2p>0$. On $\cD$, \eqref{eq:quad} is equivalent to the GARE because $1+\vartheta p>0$. By \eqref{eq:Tscalar}, the closed-loop values are
\begin{equation*}
\begin{split}
\As&=\frac{0.5}{1-0.99\cdot0.1410}\approx0.581,\\
A_{P'}&=\frac{0.5}{1-0.99\cdot0.7166}\approx1.721 .
\end{split}
\end{equation*}
So $\rho(\As)<1$ and $P'\ge0$ is a second solution. If the algorithm starts at $(P',\Gamma(P'))$, it stays there and does not converge to $(\Ps,\Gamma(\Ps))$.
\end{proof}

\begin{proposition}\label{prop:ceilrange}
Let $(a,b,d,q,r,\gamma)=(0.5,0.1,1,0.1,1,1)$, and let $\Ps\approx0.1410$ and $P'\approx0.7166$ be the two GARE solutions from the proof of Proposition~\ref{prop:second}. Then every $\bar P\in(\Ps,P')$ is a ceiling.
\end{proposition}
\begin{proof}
By \eqref{eq:Tminus},
\begin{equation*}
\T(p)-p=\frac{0.99p^2-0.849p+0.1}{1-0.99p}<0\quad\text{for }\Ps<p<P' ,
\end{equation*}
because the numerator is a parabola that opens upward and has the roots $\Ps$ and $P'$, and the denominator is positive on $\cD$. So $\T(\bar P)<\bar P$, and $\Ps$ is the only GARE solution in $[\Ps,\bar P]$. Since also $\bar P>\Ps$, and $\bar P\in\cD$ by Lemma~\ref{lem:basic}(ii), $\bar P$ is a ceiling by Definition~\ref{def:ceil}.
\end{proof}
For each such $\bar P$, Theorem~\ref{thm:global} covers $P_0\in[0,\bar P]$. A guarantee for arbitrary bounded sets of gains cannot include the endpoint $P_0=P'$, since one such set contains $\Gamma(P')$. This differs from LQR ($D=0$) with $Q\succ0$ and $(A,B)$ stabilizable, where the positive semidefinite solution is unique. In the scalar case, $BR^{-1}B^\top\succeq\gamma^{-2}DD^\top$ would imply $\vartheta\ge0$, so \eqref{eq:quad} would have at most one positive solution for $q>0$: for $\vartheta>0$ the product of the two roots is $-q/\vartheta<0$, and for $\vartheta=0$ the equation is linear. Here $\vartheta<0$.

\subsection{Divergence with a fast value step}\label{app:div}
Throughout this subsection, the assumptions of Theorem~\ref{thm:div} hold. Lemma~\ref{lem:region} gives a region that the iterates cannot leave and in which $P_k$ grows at least geometrically. The initial point $P_0=K_0=L_0=0$ lies in this region, so the theorem follows by induction.

\emph{Notation.} Write $(p,K,L)$ for the current iterate, $(p_+,K_+,L_+)$ for the next one, and $a_{\rm cl}=a-bK+dL$ for the current closed loop, with $a_{\rm cl,+}=a-bK_++dL_+$. In the scalar case the three update lines of Algorithm~\ref{alg} read
\begin{align}
p_+&=(1-\alpha)p+\alpha(q+rK^2-\gamma^2L^2+a_{\rm cl}^2p),\label{eq:sp}\\
K_+&=K-2\eta(rK-b\,p_+a_{\rm cl})\nonumber\\
&=(1-2\eta r)K+2\eta b\,p_+a_{\rm cl},\label{eq:sK}\\
L_+&=L+2\eta\sigma(d\,p_+a_{\rm cl}-\gamma^2L)\nonumber\\
&=(1-2\eta\sigma\gamma^2)L+2\eta\sigma d\,p_+a_{\rm cl} .\label{eq:sL}
\end{align}
Inserting \eqref{eq:sK} and \eqref{eq:sL} into $a_{\rm cl,+}=a-bK_++dL_+$ gives
\begin{align}
a_{\rm cl,+}&=a-bK+2\eta rbK-2\eta b^2p_+a_{\rm cl}\nonumber\\
&\quad+dL-2\eta\sigma\gamma^2dL+2\eta\sigma d^2p_+a_{\rm cl}\nonumber\\
&=a_{\rm cl}+2\eta(\sigma d^2-b^2)p_+a_{\rm cl}\nonumber\\
&\quad+2\eta rbK-2\eta\sigma\gamma^2dL .\label{eq:sc}
\end{align}
The second term expresses the competition between the controller and the disturbance described after the theorem. Let
\begin{equation}\label{eq:rhoM}
\varrho=\frac{2\sigma d}{\sigma d^2-b^2},\qquad\lambda=\frac{a-1}{a\gamma^2\varrho}.
\end{equation}
Both numbers are positive by \eqref{eq:chi} and $a>1$. The definition of $\varrho$ gives
\begin{equation}\label{eq:sigd}
\varrho(\sigma d^2-b^2)=2\sigma d .
\end{equation}
In these terms, the second condition in \eqref{eq:divstep} is
\begin{equation}\label{eq:divstep2}
2\eta\sigma d\le\lambda\alpha\,\frac{a-1}a .
\end{equation}
Indeed, \eqref{eq:rhoM} gives $\lambda\frac{a-1}a=\frac{(a-1)^2}{a^2\gamma^2\varrho}=\frac{(a-1)^2(\sigma d^2-b^2)}{2a^2\gamma^2\sigma d}$. Dividing \eqref{eq:divstep2} by $2\sigma d\,\alpha$ therefore yields the bound on $\eta/\alpha$ in \eqref{eq:divstep}.

\begin{lemma}\label{lem:region}
Let \eqref{eq:chi} and \eqref{eq:divstep} hold. If the current iterate satisfies
\begin{equation}\label{eq:region}
p\ge0,\qquad K\ge0,\qquad a_{\rm cl}\ge a,\qquad0\le L\le a_{\rm cl}\min\{\lambda p,\varrho\},
\end{equation}
then the next iterate satisfies the same conditions, and
\begin{equation}\label{eq:growth}
p_+\ge\bigl(1+\alpha(a-1)\bigr)p+\alpha q .
\end{equation}
\end{lemma}
The last condition in \eqref{eq:region} contains two bounds on $L$. The bound $L\le\lambda pa_{\rm cl}$ is the stronger one while $p$ is small, and $L\le\varrho a_{\rm cl}$ is the stronger one when $p$ is large.
\begin{proof}
\emph{(a) $p$ grows.} Multiply the two bounds $L\le\lambda pa_{\rm cl}$ and $L\le\varrho a_{\rm cl}$. Since $L\ge0$, and since $\gamma^2\lambda\varrho=\frac{a-1}a$ by \eqref{eq:rhoM},
\begin{equation*}
\gamma^2L^2\le\gamma^2\lambda\varrho\,a_{\rm cl}^2p=\frac{a-1}a\,a_{\rm cl}^2p .
\end{equation*}
Insert this into \eqref{eq:sp} and drop $rK^2\ge0$. Since $1-\frac{a-1}a=\frac1a$ and $a_{\rm cl}^2\ge a^2$,
\begin{equation*}
p_+\ge(1-\alpha)p+\alpha\Bigl(q+\frac1aa_{\rm cl}^2p\Bigr)\ge(1-\alpha)p+\alpha(q+ap)=\bigl(1+\alpha(a-1)\bigr)p+\alpha q .
\end{equation*}
This is \eqref{eq:growth}. In particular $p_+\ge p\ge0$.

We also need a lower bound for the increment $p_+-p$ in terms of $p_+$. By \eqref{eq:growth}, $p\le p_+/(1+\alpha(a-1))$, and $1+\alpha(a-1)\le a$ because $\alpha\le1$. Hence
\begin{equation}\label{eq:incr}
p_+-p\ge\Bigl(1-\frac1{1+\alpha(a-1)}\Bigr)p_+=\frac{\alpha(a-1)}{1+\alpha(a-1)}p_+\ge\frac{\alpha(a-1)}ap_+ .
\end{equation}

\emph{(b) $a_{\rm cl}$ does not decrease.} By \eqref{eq:sigd} and \eqref{eq:rhoM},
\begin{equation*}
\sigma\gamma^2d\lambda=\tfrac12\varrho(\sigma d^2-b^2)\,\gamma^2\lambda=\frac{a-1}{2a}(\sigma d^2-b^2)\le\tfrac12(\sigma d^2-b^2).
\end{equation*}
In \eqref{eq:sc} drop the nonnegative term $2\eta rbK$ and use $L\le\lambda pa_{\rm cl}\le\lambda p_+a_{\rm cl}$, which holds by \eqref{eq:region} and (a). Then
\begin{align}
a_{\rm cl,+}&\ge a_{\rm cl}+2\eta(\sigma d^2-b^2)p_+a_{\rm cl}-2\eta\sigma\gamma^2d\lambda\,p_+a_{\rm cl}\nonumber\\
&\ge a_{\rm cl}+2\eta(\sigma d^2-b^2)p_+a_{\rm cl}-\eta(\sigma d^2-b^2)p_+a_{\rm cl}\nonumber\\
&=a_{\rm cl}+\eta(\sigma d^2-b^2)p_+a_{\rm cl}\ge a_{\rm cl}\ge a .\label{eq:cgrow}
\end{align}

\emph{(c) The gains stay nonnegative.} By the first condition in \eqref{eq:divstep}, $0\le1-2\eta r\le1$ and $0\le1-2\eta\sigma\gamma^2\le1$. All other factors in \eqref{eq:sK} and \eqref{eq:sL} are nonnegative as well. So $K_+\ge0$, $L_+\ge0$ and
\begin{equation}\label{eq:Lplus}
L_+\le L+2\eta\sigma d\,p_+a_{\rm cl} .
\end{equation}

\emph{(d) First upper bound on $L_+$.} Multiply \eqref{eq:cgrow} by $\varrho$ and use \eqref{eq:sigd}. With $L\le\varrho a_{\rm cl}$ and \eqref{eq:Lplus},
\begin{equation*}
\varrho a_{\rm cl,+}\ge\varrho a_{\rm cl}+\eta\varrho(\sigma d^2-b^2)p_+a_{\rm cl}=\varrho a_{\rm cl}+2\eta\sigma d\,p_+a_{\rm cl}\ge L+2\eta\sigma d\,p_+a_{\rm cl}\ge L_+ .
\end{equation*}

\emph{(e) Second upper bound on $L_+$.} By \eqref{eq:divstep2} and \eqref{eq:incr},
\begin{equation*}
2\eta\sigma d\,p_+\le\lambda\,\frac{\alpha(a-1)}a\,p_+\le\lambda(p_+-p).
\end{equation*}
Insert this and $L\le\lambda pa_{\rm cl}$ into \eqref{eq:Lplus}, and then use $a_{\rm cl}\le a_{\rm cl,+}$ from \eqref{eq:cgrow}:
\begin{equation*}
L_+\le\lambda pa_{\rm cl}+\lambda(p_+-p)a_{\rm cl}=\lambda p_+a_{\rm cl}\le\lambda p_+a_{\rm cl,+} .
\end{equation*}

By (a)--(e), the next iterate satisfies \eqref{eq:region}.
\end{proof}
\restatediv*
\begin{proof}
At the initial point, $p=K=L=0$ and $a_{\rm cl}=a$. So \eqref{eq:region} holds at $k=0$: its last condition reads $0\le0\le0$. By Lemma~\ref{lem:region} and induction, \eqref{eq:region} and \eqref{eq:growth} hold at every index, and \eqref{eq:growth} is \eqref{eq:divgrow}. In particular $P_1\ge\alpha q>0$, and $P_{k+1}\ge(1+\alpha(a-1))P_k$ for $k\ge1$. Hence
\begin{equation*}
P_k\ge\bigl(1+\alpha(a-1)\bigr)^{k-1}\alpha q\ \xrightarrow[k\to\infty]{}\ \infty .
\end{equation*}
The proof did not use any property of the GARE.
\end{proof}

\subsection{Both regimes in one game}\label{app:cor}
\restatecor*
\begin{proof}
We first verify Assumption~\ref{as}. Here $Q=R=1>0$. By \eqref{eq:theta}, $\vartheta=1-1.5^2/4^2=1-2.25/16=0.859375$. The coefficient of $p$ in \eqref{eq:quad} is $1-1.44-0.859375=-1.299375$, so \eqref{eq:quad} reads
\begin{equation*}
\begin{split}
&0.859375\,p^2-1.299375\,p-1=0,\\
&p=\frac{1.299375\pm\sqrt{1.299375^2+4\cdot0.859375}}{2\cdot0.859375} .
\end{split}
\end{equation*}
Its roots are $p\approx2.0733$ and $p\approx-0.5613$, so there is one nonnegative solution, $\Ps\approx2.0733$. It satisfies the conditions in \eqref{eq:dom}: $r+b^2\Ps>0$, and $\gamma^2-d^2\Ps>0$ because $\gamma^2/d^2=16/2.25\approx7.11>\Ps$. By \eqref{eq:Tscalar}, the closed loop is $\As\approx1.2/(1+0.859375\cdot2.0733)\approx0.431$, so $\rho(\As)<1$. Hence Assumption~\ref{as} holds.

By Lemma~\ref{lem:ceil} a ceiling $\bar P$ exists, and $P_0=0\in[0,\bar P]$. Theorem~\ref{thm:global} therefore gives linear convergence from $P_0=K_0=L_0=0$ if $\eta$ and $\alpha/\eta$ are small. Moreover $a=1.2>1$, $q,r,\gamma,b,d>0$, and $\sigma d^2=2.25>1=b^2$, which is \eqref{eq:chi}. So Theorem~\ref{thm:div} gives divergence from the same initial point if $\eta$ and $\eta/\alpha$ are small. Here the two bounds in \eqref{eq:divstep} are $\eta\le\frac1{32}$ and $\eta/\alpha\le\frac{0.2^2\cdot1.25}{4\cdot1.2^2\cdot1.5^2\cdot4^2}\approx2.41\times10^{-4}$.
\end{proof}

\begin{proposition}\label{prop:vi}
For the game of Corollary~\ref{cor}, exact value iteration $P_{k+1}=\T(P_k)$ converges to $\Ps$ from every $P_0\in[0,\gamma^2/d^2)$.
\end{proposition}
\begin{proof}
For this game, $\vartheta>0$, so by \eqref{eq:Tscalar} the map $\T$ is increasing and concave on $[0,\gamma^2/d^2)$. By \eqref{eq:Tminus}, $\T(p)-p$ is positive below $\Ps$ and negative above it in this interval. Monotonicity prevents an iterate from crossing $\Ps$: if $p\le\Ps$, then $p\le\T(p)\le\T(\Ps)=\Ps$, and if $p\ge\Ps$, then $\Ps\le\T(p)\le p$. So the iterates of exact value iteration are monotone and bounded. They converge, and by continuity the limit is a GARE solution in this interval, which must be $\Ps$. Thus exact value iteration converges to $\Ps$ from every $P_0$ in the interval.
\end{proof}
The divergence in Corollary~\ref{cor} arises from the interaction of the value step with inexact gains.

Choosing $\sigma d^2<b^2$ reverses the sign of the coefficient of $p_+a_{\rm cl}$ in \eqref{eq:sc}, but it does not guarantee convergence.
\begin{proposition}\label{prop:reverse}
Let $(a,b,d,q,r,\gamma)=(4,1,1,1,1,8)$, $\sigma=1/64$, $\alpha=1$ and $\eta=0.01$. Then $\sigma d^2<b^2$, and the GARE has a solution $\Ps\approx16.30$ in $\cD$ with $\As\approx0.235$. Nevertheless, Algorithm~\ref{alg} started at $P_0=K_0=L_0=0$ satisfies $P_k\to\infty$.
\end{proposition}
\begin{proof}
Here $\sigma d^2=1/64<1=b^2$. By \eqref{eq:theta}, $\vartheta=1-1/64=63/64$. The values of $\Ps$ and $\As$ follow from \eqref{eq:quad} and \eqref{eq:Tscalar}.

\emph{Reduction to two variables.} Here $2\eta r=2\eta\sigma\gamma^2=0.02$, so \eqref{eq:sK} and \eqref{eq:sL} read
\begin{equation*}
K_+=0.98K+0.02p_+a_{\rm cl},\qquad L_+=0.98L+\tfrac{0.02}{64}p_+a_{\rm cl} .
\end{equation*}
From $K_0=L_0=0$ they preserve $L=K/64$. The closed loop is then $c:=a_{\rm cl}=4-K+K/64=4-\vartheta K$. In \eqref{eq:sp}, $rK^2-\gamma^2L^2=K^2-64K^2/64^2=\vartheta K^2$. Moreover, $c_+=4-\vartheta K_+=4-0.98\vartheta K-0.02\vartheta p_+c$, and $\vartheta K=4-c$. Hence
\begin{equation*}
p_+=1+\vartheta K^2+c^2p,\qquad c_+=(0.98-0.02\vartheta p_+)c+0.08 .
\end{equation*}
\emph{Three steps.} Starting from $p_0=0$, $K_0=0$, $c_0=4$, we get
\begin{equation*}
\begin{aligned}
p_1&=1, & c_1&\approx3.921, & K_1&=0.08,\\
p_2&\approx16.38, & c_2&\approx2.658, & K_2&\approx1.363,\\
p_3&\approx118.6, & c_3&\approx-3.5205 . &&
\end{aligned}
\end{equation*}
In particular $p_3>118$ and $c_3<-3.52$.

\emph{Growth.} Suppose $p\ge100$ and $|c|\ge3$. Then $p_+\ge c^2p\ge9p\ge900$. Hence $0.02\vartheta p_+-0.98\ge0.02\vartheta\cdot900-0.98>16$, and
\begin{equation*}
\begin{split}
|c_+|&\ge(0.02\vartheta p_+-0.98)|c|-0.08\\
&\ge3(0.02\vartheta\cdot900-0.98)-0.08>3 .
\end{split}
\end{equation*}
So both conditions hold again after the step, and $p$ grows by at least the factor $9$ each time. Thus $p_k\to\infty$.
\end{proof}

\subsection{Divergence from a stabilizing initial pair}\label{app:stable}
In this subsection, the data are those of Proposition~\ref{prop:stable-start}, so $\vartheta=63/64$. Write $p=P_k$, $c=2-K+L$ and $v=L-K/64$, and use $+$ for the next step. Here $c$ is the closed-loop coefficient.
\begin{lemma}\label{lem:stvars}
In these variables, Algorithm~\ref{alg} reads
\begin{align}
p_+&=(1-\alpha)p+\alpha\left(1+\frac{(2-c)^2-64v^2}{\vartheta}+c^2p\right),\label{eq:stp}\\
v_+&=(1-2\eta)v,\qquad c_+-c=2\eta(2-c-\vartheta p_+c).\label{eq:stc}
\end{align}
\end{lemma}
\begin{proof}
We rewrite \eqref{eq:sp}--\eqref{eq:sL} in these variables. First, $2-c=K-L$, and
\begin{align*}
(2-c)^2-64v^2=(K-L)^2-64\Bigl(L-\frac K{64}\Bigr)^2&=K^2-2KL+L^2-64L^2+2KL-\frac{K^2}{64}\\
&=\vartheta K^2-63L^2=\vartheta(K^2-64L^2).
\end{align*}
So the term $rK^2-\gamma^2L^2=K^2-64L^2$ in \eqref{eq:sp} equals $((2-c)^2-64v^2)/\vartheta$. Second, $2\eta\sigma\gamma^2=2\eta$, so \eqref{eq:sK} and \eqref{eq:sL} read
\begin{equation*}
K_+=(1-2\eta)K+2\eta p_+c,\qquad L_+=(1-2\eta)L+\tfrac{2\eta}{64}p_+c .
\end{equation*}
In $v_+=L_+-K_+/64$ the terms with $p_+c$ cancel. In $c_+=2-(K_+-L_+)$ we use $K-L=2-c$ and $1-\frac1{64}=\vartheta$, which gives $c_+=2-(1-2\eta)(2-c)-2\eta\vartheta p_+c$. This proves \eqref{eq:stp} and \eqref{eq:stc}.
\end{proof}
\begin{lemma}\label{lem:stentry}
Under the assumptions of Proposition~\ref{prop:stable-start}, there is an index $m$ with $c_m\ge2$ and $p_m\le-3$.
\end{lemma}
\begin{proof}
Write $y=-p$. Changing signs in \eqref{eq:stp} and using $p_+=-y_+$ in \eqref{eq:stc}, the iteration reads
\begin{align}
y_+&=(1-\alpha)y+\alpha\Bigl(\frac{64v^2-(2-c)^2}\vartheta-1+c^2y\Bigr),\label{eq:sty}\\
v_+&=(1-2\eta)v,\qquad c_+=c+2\eta(2-c+\vartheta y_+c).\label{eq:stcy}
\end{align}
We must show that $c\ge2$ and $y\ge3$ hold at some index. Initially $y=0$, $c=\frac12$ and $v=v_0:=1-\frac5{128}=\frac{123}{128}>0.96$. Moreover $\eta\le\alpha/100\le0.01$. The idea is to compare the changes of $c$ and $v$ in each step with the change of $y$.

\emph{Stage 1: $y$ reaches $3$.} We claim that the following bounds hold as long as $y<3$:
\begin{equation}\label{eq:st1}
y\ge0,\qquad\tfrac12\le c\le\tfrac12+0.002\,y,\qquad v\ge v_0-0.001\,y .
\end{equation}
They hold initially. Suppose they hold at the current index and $y<3$. Then $\frac12\le c\le1$ and $v\ge0.96-0.003>0.9$. So $(2-c)^2\le\frac94$, and since $0<\vartheta<1$ and $64\cdot0.9^2-\frac94>0$,
\begin{equation*}
\frac{64v^2-(2-c)^2}\vartheta-1\ge64\cdot0.9^2-\tfrac94-1=48.59>48 .
\end{equation*}
By \eqref{eq:sty}, $0\le1-c^2\le1$ and $0\le y<3$,
\begin{equation}\label{eq:stinc}
y_+-y=\alpha\Bigl(\frac{64v^2-(2-c)^2}\vartheta-1-(1-c^2)y\Bigr)\ge\alpha(48-3)=45\alpha>0 .
\end{equation}
In particular $y_+\ge0$. In \eqref{eq:stcy}, $2-c>0$ and $y_+c\ge0$, so $c_+\ge c\ge\frac12$. Since $v\le1$, $\eta\le\alpha/100$ and \eqref{eq:stinc},
\begin{equation*}
v-v_+=2\eta v\le0.02\alpha\le0.001\cdot45\alpha\le0.001(y_+-y).
\end{equation*}
Hence $v_+\ge v_0-0.001\,y_+$. If $y_+<3$, then also, by \eqref{eq:stcy} with $2-c\le\frac32$, $\vartheta<1$ and $c\le1$,
\begin{equation*}
c_+-c\le2\eta\bigl(\tfrac32+3\bigr)=9\eta\le0.09\alpha=0.002\cdot45\alpha\le0.002(y_+-y),
\end{equation*}
and $c_+\le\frac12+0.002\,y_+$. So \eqref{eq:st1} holds at the next index if $y_+<3$. By \eqref{eq:stinc}, $y$ grows by at least $45\alpha$ in each such step, so $y\ge3$ is reached after finitely many steps. At the first index with $y\ge3$, the previous iterate satisfied \eqref{eq:st1} with $y<3$. So $c\ge\frac12$ and
\begin{equation*}
v\ge(1-2\eta)(v_0-0.003)\ge0.98\cdot0.957>0.93 .
\end{equation*}
Since $\frac12\cdot0.93^2=0.43245$, we have at this index
\begin{equation}\label{eq:st2}
y\ge3,\qquad c\ge\tfrac12,\qquad v\ge0,\qquad cv^2\ge0.43 .
\end{equation}

\emph{Stage 2: $c$ reaches $2$.} Suppose \eqref{eq:st2} holds and $c<2$. Then $v^2\ge0.43/2=0.215$ and $0<2-c\le\frac32$, so
\begin{equation*}
\frac{64v^2-(2-c)^2}\vartheta-1\ge64\cdot0.215-\tfrac94-1=10.51>3 .
\end{equation*}
By \eqref{eq:sty} with $c^2y\ge0$, $y_+\ge(1-\alpha)y+3\alpha\ge3$. In \eqref{eq:stcy} drop $2-c>0$ and use $2\vartheta y_+\ge6\cdot\frac{63}{64}>5.9$:
\begin{equation}\label{eq:stgrow}
c_+\ge(1+2\eta\vartheta y_+)c\ge(1+5.9\eta)c .
\end{equation}
Since $(1-2\eta)^2\ge1-4\eta$ and $0<\eta\le0.01$,
\begin{equation*}
c_+v_+^2\ge(1+5.9\eta)(1-4\eta)cv^2=(1+1.9\eta-23.6\eta^2)cv^2\ge cv^2\ge0.43 ,
\end{equation*}
where the third step uses $23.6\eta^2\le0.236\eta\le1.9\eta$. So \eqref{eq:st2} holds at the next index as well. By \eqref{eq:stgrow}, $c$ grows by at least the factor $1+5.9\eta>1$ in each step with $c<2$. So $c\ge2$ is reached after finitely many steps. At the first such index $m$, \eqref{eq:st2} still holds, so $c_m\ge2$ and $p_m=-y\le-3$.
\end{proof}

\restatestable*
\begin{proof}
\emph{Assumption~\ref{as}.} By \eqref{eq:theta}, $\vartheta=1-1/64=63/64$. Equation \eqref{eq:quad} is $\frac{63}{64}p^2+(1-4-\frac{63}{64})p-1=0$. Multiplying by $64$ gives $f(p):=63p^2-255p-64=0$. The product of its roots is negative, so there is a unique positive root. Since $f(4)=1008-1020-64<0$ and $f(5)=1575-1275-64>0$, this root $\Ps$ lies in $(4,5)$. By \eqref{eq:dom}, $\cD=\{p:1+p>0,\ 64-p>0\}=(-1,64)$, so $\Ps\in\cD$. By \eqref{eq:Tscalar}, $0<\As=2/(1+\vartheta\Ps)<1$, because $\vartheta\Ps>4\cdot\frac{63}{64}>1$. Since also $Q=R=1>0$, Assumption~\ref{as} holds.

\emph{The initial pair.} The two initial closed-loop coefficients are $a-bK_0=2-\frac52=-\frac12$ and $a-bK_0+dL_0=-\frac12+1=\frac12$. Both have modulus less than one. With $u=-K_0x$ the system is $x_{t+1}=-\frac12x_t+w_t$, so the transfer function from $w$ to $(x,u)$ is $[1,\,-5/2]^\top/(z+1/2)$. On the unit circle $|z+\frac12|\ge\frac12$, with equality at $z=-1$. The peak norm is therefore $\sqrt{1+25/4}\,/\,\frac12=2\sqrt{29/4}=\sqrt{29}<8=\gamma$. This is the $\ell_2$-gain of the initial controller.

\emph{Growth.} By Lemma~\ref{lem:stentry}, $c\ge2$ and $p\le-3$ hold at some index $m$. Let $c\ge2$ and $p\le-3$. Then $0\le c-2\le c$, so $(2-c)^2\le c^2$. We also drop the term $-64v^2\le0$. The expression in parentheses in \eqref{eq:stp} is therefore at most $1+c^2/\vartheta-c^2|p|=1+c^2(1/\vartheta-|p|)$. Here $1/\vartheta-|p|\le\frac{64}{63}-3<0$ and $c^2\ge4$, so
\begin{equation*}
1+c^2\Bigl(\frac1\vartheta-|p|\Bigr)\le1+\frac4\vartheta-4|p|\le-2|p| .
\end{equation*}
The last inequality holds because $1+4/\vartheta=1+\frac{256}{63}<6\le2|p|$. Since $p=-|p|$, \eqref{eq:stp} gives
\begin{equation*}
p_+\le(1-\alpha)p-2\alpha|p|=(1-\alpha)p+2\alpha p=(1+\alpha)p\le p\le-3 .
\end{equation*}
With $-\vartheta p_+c=\vartheta|p_+|c$, \eqref{eq:stc} gives $c_+-c=2\eta[2+(\vartheta|p_+|-1)c]>0$, because $\vartheta|p_+|\ge3\cdot\frac{63}{64}>1$. Hence $c_+\ge2$ and $p_+\le-3$, so the two conditions persist. By induction from the index $m$, $p_{m+j}\le(1+\alpha)^jp_m\le-3(1+\alpha)^j$ for all $j\ge0$. Thus $P_k\to-\infty$.
\end{proof}

\begin{remark}\label{rem:PG0}
In Proposition~\ref{prop:stable-start}, the fixed-pair cost matrix solves \eqref{eq:PG}, that is, $P_{G_0}=q+rK_0^2-\gamma^2L_0^2+(\frac12)^2P_{G_0}$. Hence $P_{G_0}=(1+25/4-64)/(1-1/4)=-227/3$. This is outside $\cD=(-1,64)$, even though $P_0=0\in\cD$.
\end{remark}
\end{document}